\documentclass[12pt]{amsart}

\usepackage[left=1.2in, right=1.2in, top=1in, bottom=1in]{geometry}

\usepackage{amsmath,amsthm,amsfonts,amssymb,mathrsfs,mathtools, bbm}
\usepackage{graphicx} 
\usepackage{xcolor}
\usepackage{float}
\usepackage[normalem]{ulem}
\usepackage[font=footnotesize,labelfont=bf]{caption}
\usepackage{amsaddr}
\usepackage{enumitem}

\usepackage{hyperref}
\hypersetup{
    colorlinks=true, 
    linktoc=all, 
    linkcolor=black, 
    citecolor=black 
}
\usepackage[nocompress]{cite} 

\usepackage{mathtools}
\mathtoolsset{showonlyrefs=false} 

\newcommand{\R}{\mathbb{R}} 
\newcommand{\N}{\mathbb{N}} 
\renewcommand{\S}{\mathbb{S}} 
\newcommand{\eps}{\varepsilon} 

\newcommand{\diff}{\,\mathrm{d}} 
\newcommand{\radonR}{\mathscr{R}}
\newcommand{\e}{\mathrm{e}}

\newcommand{\norm}[2]{\Vert #1 \Vert_{#2}}
\DeclareMathOperator{\supp}{supp}

\newtheorem{thm}{Theorem}

\newtheorem{proposition}{Proposition}
\newtheorem{lemma}{Lemma}
\theoremstyle{definition}
\newtheorem{assumption}{Assumption}

\newtheorem{definition}{Definition}
\theoremstyle{remark}
\newtheorem{remark}{Remark}

\DeclareMathOperator{\dist}{dist}

\title[Inverse problems for wave equations with nonsmooth nonlinearities]{Inverse problems for semilinear wave equations with unbounded coefficients and nonsmooth power type nonlinearities}
\author[S. Anttila and T. Tyni]{Suvi Anttila and Teemu Tyni}
\address{Research Unit of Applied and Computational Mathematics,\\ University of Oulu, Finland}

\begin{document}

\begin{abstract}

We study inverse problems for semilinear wave equations with nonsmooth power type nonlinearities in
$\Omega\times(0,T)$, where $\Omega\subset\mathbb{R}^n$, $n\geq 1$, is a bounded convex domain.
For the nonlinearity $q|u|^r u$ with $r>0$ and a time-dependent coefficient $q\in L^p$, we show that the Dirichlet-to-Neumann map uniquely determines $q$ in the causal set, which is the largest set where this is possible.
If $q$ does not vanish identically there, the exponent $r$ is determined as well.
Previous results based on higher order linearization require integer exponents and smooth coefficients.
More generally, for nonlinearities given by finite sums of such terms, the Dirichlet-to-Neumann map determines all the coefficients in the causal set and all exponents whose coefficients do not vanish identically there. %
Since higher order linearization is not available for nonsmooth nonlinearities, we use the homogeneity of the nonlinearity to derive integral identities for products of plane waves, and invert them using a support theorem for the Radon transform of $L^1$ functions.
\end{abstract}

\maketitle

\section{Introduction}

We study an inverse boundary value problem for a nonlinear wave equation in Euclidean space, allowing the nonlinearity to be nonsmooth. Let $r > 0, n \geq 1, T > 0$ and let $\Omega \subset \R^n$ be a bounded
convex domain with smooth boundary. As a motivating example, we consider the nonlinear wave equation with a (possibly) non-integer power type nonlinearity
\begin{equation}\label{eq: wave-eq quru}
    \begin{cases}
        \partial_t^2 u - \Delta u + q |u|^r u = 0, &\text{ in } \Omega \times [0, T] =: \Omega_T, \\
        u = f, &\text{ on } \partial \Omega \times (0, T) =: \Sigma,\\
        u|_{t = 0} = \partial_t u|_{t = 0} = 0, &\text{ in } \Omega 
    \end{cases}
\end{equation}
where $\Delta=\sum_{k=1}^n\partial_{x_k}^2$ is the Laplacian and the time-dependent potential $q(x, t)$ belongs to $L^p(\Omega_T)$.

Let $H^s$ denote the standard $L^2$-based Sobolev space of order $s \in \R$. For $\kappa > 0$, we define
\begin{equation*}\label{eq: defining H^1_kappa0}
    H^1_{\kappa,0}(\Sigma):=\{f\in H^1(\Sigma) : \Vert f \Vert_{H^1(\Sigma)}<\kappa,f\big|_{t=0}=0\} \subset H^1(\Sigma).
\end{equation*}
In Section~\ref{sec: forward}, we prove that the forward problem is well posed for $f\in H^1_{\kappa,0}(\Sigma)$ with $\kappa$ sufficiently small. 
The inverse problem is to recover the potential $q(x,t)$ and, if $q$ is nonvanishing, the exponent $r$ from the Dirichlet-to-Neumann map (DN map)
defined as
\begin{align*}
    \Lambda_q : H^{1}_{\kappa,0}(\Sigma) \to L^2(\Sigma), \hspace{0.3cm} \Lambda(f) = \partial_{\nu} u|_{\Sigma},
\end{align*}
where $u$ satisfies the nonlinear wave equation and $\nu$ is the outward unit normal of the lateral boundary $\Sigma$.

More generally, we look at polyhomogeneous nonlinearities, which are finite sums of positively homogeneous functions with possibly non-integer degrees, which we sometimes call fractional degrees. In this work, we show that the corresponding DN-map uniquely determines all the coefficients in the causal set, which is optimal in the sense that the DN-map carries no information outside of the set. Also, if the coefficients do not identically vanish in the causal set, the degrees of homogeneity are uniquely determined by the DN-map.

An effective tool for solving inverse problems related to nonlinear partial differential equations is \emph{higher order linearization}, which uses the nonlinearity itself as an additional source of information. The high level idea is to introduce small parameters into the boundary or source data and then differentiate the nonlinear equation repeatedly with respect to these parameters. This reduces the nonlinear inverse problem to a statement involving solutions of the associated linear equations. The method was first introduced for the wave equation $\square_gu+au^2=f$ by Kurylev, Lassas, and Uhlmann in \cite{kurylev_inverse_2018}. Their work investigated an inverse problem for the scalar wave equation with a quadratic nonlinearity in a Lorentzian manifold. They showed that the conformal class of the metric, topology, and differentiable structure of the accessible causal diamond can be determined from local measurements of solutions to the wave equation.

Subsequently, higher order linearization has been extensively used to study inverse problems for nonlinear equations. Let us name some works that are relevant to this paper. For nonlinear wave equations, inverse problems have been studied in Euclidean spaces \cite{lassas_uniqueness_2022, lin_determining_2024} and on Lorentzian manifolds \cite{lassas_inverse_2018, wang_inverse_2019, feizmohammadi_recovery_2022, hintz_inverse_2022, lassas_stability_2025}. Semilinear wave equations with more general nonlinearities have been studied in \cite{kian_determination_2021, sabarreto_recovery_2024, hu_deconvolutional_2025}, and related linearization arguments have also been used for nonlocal wave-equations in \cite{lin_optimal_2025}, where the authors uniquely determined polyhomogeneous nonlinearities. For nonlinear elliptic equations, we refer to \cite{feizmohammadi_inverse_2020, krupchyk_remark_2020, krupchyk_partial_2021}. Specifically, elliptic equations with power type nonlinearities were studied in \cite{lassas_inverse_2021, nurminen_determining_2023}, and fractional power type nonlinearities in \cite{liimatainen_inverse_2022}. Low regularity coefficients were considered in \cite{nurminen_determining_2023, johansson_inverseLowRegularity_2026}, and general nonlinearities in \cite{johansson_inverseGeneralNonlin_2026}.

The inverse problem for the nonlinear wave equation in $\R^{n + 1}$ with an integer order power type nonlinearity $a = q u^m$, where $m \geq 2$ is an integer, was investigated in \cite{lassas_uniqueness_2022}, and the numerical implementations of this approach were subsequently studied in \cite{lassas_inverseNumerical_2024, anttila_2026_xRay}. The aforementioned works investigate recovering an unknown potential $q$ from the DN-map, similarly to this work. To solve the inverse problem, the authors use higher order linearization, which in this case means using boundary data $f = \eps_1 f_1 + \cdots + \eps_m f_m$ and looking at the $m$th order Fr\'echet derivative of the nonlinear solution map $f \mapsto u$ with respect to the small parameters $\eps_1, \ldots, \eps_m$ at zero. For the nonlinearity $a = q |u|^r u$, where $r > 0$ is non-integer, we cannot directly use this method since the nonlinearity is only $\lfloor r \rfloor + 1$ times differentiable at zero, and its derivatives up to order $\lfloor r \rfloor + 1$ vanish there so these linearizations do not carry new information.

Our approach is a linearization of fractional order and uses only one derivative of the solution map.
A related method was used for elliptic equations in \cite{liimatainen_inverse_2022}. Let us briefly explain our approach for the example equation~\eqref{eq: wave-eq quru}. We use a single small parameter $\eps$ and boundary data $f = \eps f_1$. The solution map is Fr\'echet differentiable at zero (see Section~\ref{sec: differentiability}), so $\frac{u}{\eps} \to v$ as $\eps \to 0$, where $v$ solves the linear wave equation with boundary data $f_1$. Instead of differentiating further, we use the positive homogeneity of the nonlinearity and prove that $\eps^{-(r + 1)} q |u|^r u \to q |v|^r v$ as $\eps \to 0$. Introducing an auxiliary wave $v_0$ with zero final data, and integrating over $\Omega_T$, we obtain that the DN-map determines the integral $\int q |v|^r v v_0$ for every admissible pair of linear solutions $v, v_0$. This turns the nonlinear inverse problem into a question of whether the product of linear waves $|v|^r v v_0$ can be made to concentrate suitably.

We choose $v$ and $v_0$ as plane waves with concentrating Gaussian profiles that travel in opposite directions. The product $|v|^r v v_0$ can be arranged to concentrate on a hyperplane $\{ x \cdot \theta = \eta \}$ at a fixed time $t = t_0$, and the integral identity yields the Radon transform of $q(\cdot, t_0)$ along that hyperplane. 
Due to finite speed of propagation, waves sent from the boundary $\Sigma$ cause some limitations on the region that can be accessed.
By a support theorem for the Radon transform of $L^1$ functions, this determines $q(\cdot, t_0)$ at the points of $\Omega$ whose distance to $\partial \Omega$ is less than $\min\{t_0, T - t_0\}$, meaning $q$ is determined in the causal diamond of the lateral boundary.

Our argument does not directly extend to general Lorentzian manifolds, since the choice of waves we use relies on the Euclidean structure. Specifically, we use explicit non-negative and non-oscillatory plane waves whose product concentrates on a spacelike submanifold of codimension two. On manifolds, the analogs of such waves are progressing waves such as those of Friedlander \cite{friedlander_wave_1975}. These could potentially be used to recover integrals of $q$ over intersections of null hypersurfaces, which are considered generalizations of the Radon transforms, but the injectivity of the arising ray transforms is open on general Lorentzian manifolds. For nonlinearities of integer order or sufficiently large $r>0$, we expect one can instead use (oscillatory) Gaussian beams that travel along lightlike geodesics (light rays) and intersect at a point, recovering $q$ pointwise~\cite{feizmohammadi_recovery_2022,lassas_stability_2025}. However, this approach uses higher derivatives to produce products of sufficiently many beams, which is not available for nonsmooth or low regularity nonlinearities.

Let us mention some results on inverse problems for linear waves. Uniqueness for the inverse problem of recovering coefficient functions from a linear wave equation with vanishing initial data was originally achieved using the boundary control method by Belishev \cite{belishev_approach_1987} and Belishev and Kurylev \cite{belishev_reconstruction_1992}. See also \cite{kachalov_inverse_2001,eskin_inverse_2007}. Based on Tataru's unique continuation principle \cite{tataru_uniqueContinuation_1995}, the  boundary control method requires the coefficients to be time-independent or real-analytic in time. On Riemannian manifold, the method has been extended to partial data in, for example \cite{lassas_inverse_2014, kurylev_inverseLinear_2018, kian_unique_2019}. The results in \cite{alexakis_lorentzianMinkowski_2024, alexakis_lorentzianCurvatureBounds_2022} relax the assumptions on time dependence under certain curvature bounds, in particular for metrics close to the Minkowski metric. The authors of \cite{oksanen_rigidity_2026} consider the rigidity question of distinguishing a sound speed or a Riemannian metric from the Euclidean metric from scattering data.
Closer to our setting, inverse problems for linear wave equations with time-dependent lower order terms have been studied in \cite{stefanov_inverse_1989, stefanov_inverse_2018, feizmohammadi_recovery_2021}. These works consider the recovery of the coefficient functions by applying propagation of singularities along bicharacteristics to determine the light ray transform of the coefficient function. These results do not apply to our nonlinear setting. For example, the first linearization of $\square u + q|u|^ru=0$ around $u=0$ is the linear wave equation $\square v=0$, which contains no information about the potential $q$. The useful information lies at the $r+1$-st linearization (as above), which gives the source problem $\square w+q|v|^r v=0$, where the unknown potential is multiplied by the known linear wave $|v|^r v$. Recovering $q$ from this source problem is the inverse problem we solve after applying our linearization method.

\subsection{Main results}\label{sec: main results}

Let us denote the wave operator by $\Box := \partial_t^2 - \Delta$ and formulate our nonlinear wave equation as 
\begin{equation}\label{eq: main nonlinear wave-eq}
    \begin{cases}
        \Box u(x, t) + a(x, t, u) = 0, & \text{ in } \Omega_T,\\
        u(x, t) = f(x, t), & \text{ on } \Sigma,\\
        u(x, 0) = \partial_t u(x, 0) = 0, &\text{ in } \Omega.
    \end{cases}
\end{equation}
We state the assumptions on the nonlinearity $a$ separately in each case.

We first consider general nonlinearities that satisfy the following Carath\'eodory and Lipschitz-type conditions:
\begin{assumption}\label{assu: cond for a}
    $a : \Omega_T \times \R \to \R$ 
    is a Carath\'eodory function with the following properties.
    \begin{enumerate}[label=(\roman*)]
        \item $a(x, t, 0) = 0$ for almost all $(x, t) \in \Omega_T$
        \item There exists a nonnegative function $b(x, t) \in L^p(\Omega_T)$ such that
            \begin{equation*}
                |a(x, t, u) - a(x, t, v)| \leq b(x, t)(|u|^r + |v|^r)|u - v|
            \end{equation*} 
            for almost all $(x, t) \in \Omega_T$ and all $u, v \in \R$, with 
            $r$ and $p$ satisfying
            \begin{equation*}
                \begin{cases}
                    2 \leq p \leq \infty, \text{ and } 0 < r < \infty, &\text{ if } n = 1,\\
                    2 < p \leq \infty, \text{ and } 0 < r < \infty, &\text{ if } n = 2,\\
                    \frac{2n}{2r + 2- rn} \leq p \leq \infty, \text{ and } 0 < r < \frac{2}{n - 2}, &\text{ if } n \geq 3.
                \end{cases}
            \end{equation*}
    \end{enumerate}
\end{assumption}

The results for the forward problem in Section~\ref{sec: forward} are for a nonlinearity satisfying Assumption~\ref{assu: cond for a}.
An example of a function $a$ that satisfies Assumption~\ref{assu: cond for a} is the fractional power type nonlinearity of equation~\eqref{eq: wave-eq quru}.
If, in addition, $a$ is positively homogeneous of degree $r+1$ in its last variable, that is, $a(x, t, \lambda s) = \lambda^{r+1} a(x, t, s)$ for all
$\lambda>0$ and $s\in\R$, then
\begin{equation}\label{eq: general pos. hom. nonlinearity}
    a(x,t,u) = q^+(x,t)u_+^{r+1} - q^-(x,t)u_-^{r+1}
\end{equation}
where $u_\pm=\max\{0,\pm u\}$, $q^+(x,t)=a(x,t,1)$, and $q^-(x,t)=-a(x,t,-1)$. Both coefficients belong to $L^p(\Omega_T)$ by Assumption~\ref{assu: cond for a}. If moreover $q^+(x,t)=q^-(x,t)=q$, we get $a(x, t, u) = q(x, t) |u|^r u$, with $q \in L^p(\Omega_T)$, as in equation~\eqref{eq: wave-eq quru}. If $r$ is an integer and $q^-=(-1)^rq^+$, we get the monomial $a(x,t,u)=q^+(x,t)u^{r+1}$.

Due to the finite propagation speed of solutions to the wave equations, there are limitations on the region where we can recover information about the nonlinear term $a$ from the DN-map $\Lambda$. Therefore, we consider solving the inverse problems in the causal set defined as follows. Later, in Lemma~\ref{lemma: causal representative}, we show that the causal set is optimal, in the sense that the inverse problem can be solved at most in the causal set.
\begin{definition}[Causal set]\label{def: causal set}
    Let $d_\Omega(x) := \dist(x, \partial\Omega)$ denote the Euclidean distance from $x$ to $\partial \Omega$, and let $d(t) := \min(t, T - t)$. We define the \emph{causal set} $D$ by
    \begin{equation}\label{eq: causal set D}
        D := \{(x, t) \in \Omega_T : d_\Omega(x) < d(t)\}.
    \end{equation}
\end{definition}

For example, if $\Omega = \mathbb{B}_R(0)$ is a ball of radius $R$, then $D = \{(x, t) : R - |x| < \min(t, T - t)\}$ is the complement in $\Omega_T$ of two cones. In the lower cone $\{d_\Omega(x) \geq t\}$ no signal from $\Sigma$ has arrived yet, and a signal from the upper cone $\{d_\Omega(x) \geq T - t\}$ does not reach $\Sigma$ before time $T$.
Throughout this work, $\Omega\subset\R^n$ is a bounded convex domain with a smooth boundary, $n\ge1$, and $D$ denotes its causal set.

Our first result, introduced in Theorem~\ref{thm: uniqueness for one q}, states that the DN-map uniquely determines the unknown potential $q$ in the nonlinearity $a = q |u|^r u$. The same argument determines both coefficients of the general positively homogeneous nonlinearity \eqref{eq: general pos. hom. nonlinearity}. We return to this at the end of Section~\ref{sec: recovering q}.
\begin{thm}\label{thm: uniqueness for one q}
    Let $p$ and $r$ satisfy Assumption~\ref{assu: cond for a}, let $q_j\in L^p(\Omega_T)$, and let $\Lambda_j$ denote the DN map for
    \begin{equation*}
    \begin{cases}
        \square u_j + q_j |u_j|^r u_j = 0, & \text{ in } \Omega_T,\\
        u_j = f, & \text{ on } \Sigma,\\
        u_j(x, 0) = \partial_t u_j(x, 0) = 0, &\text{ in } \Omega
    \end{cases}
    \end{equation*}
    for $j = 1, 2$.
    
    Assume that $\Lambda_1 = \Lambda_2$. Then
    \begin{equation*}
        q_1 = q_2 \text{ a.e. in } D.
    \end{equation*}
\end{thm}

Next, we consider nonlinear terms that are sums of positively homogeneous functions.
Let $a:\R\to\R$ be positively homogeneous of degree $r+1$. Then $a(0)=0$, and $a$ is determined by its values at $\pm1$ as
\begin{equation*}
    a(s)=c^+s_+^{r+1}-c^-s_-^{r+1},\qquad c^\pm:=\pm a(\pm1),
\end{equation*}
where $s_\pm=\max\{0,\pm s\}$.
If the nonlinearity $a$ in our wave equation \eqref{eq: main nonlinear wave-eq} is a sum of positively homogeneous functions, with a possible remainder term, we call it \emph{polyhomogeneous}. From now on, we denote the polyhomogeneous nonlinearities with an $\mathbf{a}$ in bold.

Let $N \in \N_+$ and 
\begin{equation*}
    \mathcal{E} := \{ r_1, \ldots, r_N \}, \qquad 0<r_1 < \cdots < r_N
\end{equation*}
be a finite set of exponents. We compare two polyhomogeneous nonlinearities $\mathbf{a}_1$ and $\mathbf{a}_2$ defined as
\begin{equation}\label{eq: polyhomogeneous a}
    \mathbf{a}_\ell(x, t, s) = \sum_{r \in \mathcal{E}} a_{r,\ell}(x,t,s) + R_{N, \ell}(x, t, s), \qquad \ell = 1, 2
\end{equation}
where
\begin{equation}\label{eq: homogeneous terms}
    a_{r,\ell}(x,t,s)=q_{r,\ell}^+(x,t)s_+^{r+1}-q_{r,\ell}^-(x,t)s_-^{r+1}
\end{equation}
with all $q_{r, \ell}^\pm \in L^p(\Omega_T)$, the remainder bound
\begin{equation}\label{eq: remainder bound}
    |R_{N, \ell}(x, t, s)| \leq b_N(x, t) \, |s|^{r_{N+1} + 1}, \qquad b_N \in L^p(\Omega_T), \qquad r_{N + 1} > r_N,
\end{equation}
and the Lipschitz-type bound
\begin{equation}\label{eq: polyhomogeneous Lipschitz bound}
    |\mathbf{a}_\ell(x, t, s) - \mathbf{a}_\ell(x, t, s')| \leq b(x, t) \sum_{k = 1}^{N+1} \big( |s|^{r_k} + |s'|^{r_k} \big) |s - s'|, \qquad b \in L^p(\Omega_T)  
\end{equation}
for almost all $(x, t) \in \Omega_T$ and all $s, s' \in \R$, where $R_{N, \ell}$ is a Carath\'eodory function and every exponent $r_1, \ldots, r_{N+1}$ satisfies the conditions of Assumption~\ref{assu: cond for a}. If both $R_{N,\ell}$ vanish, we take the Lipschitz bounds up to the $N$th term only.

The following result states that the DN-map uniquely determines all coefficients $q_{r, \ell}^\pm$. Here, similarly to Theorem~\ref{thm: uniqueness for one q}, we assume the set of exponents $\mathcal{E}$ to be known. 
\begin{thm}\label{thm: polyhomogeneous potentials}
    Let $\mathbf{a}_1, \mathbf{a}_2$ be as in \eqref{eq: polyhomogeneous a}--\eqref{eq: polyhomogeneous Lipschitz bound} and let $\Lambda_\ell$ be the DN-map of \eqref{eq: main nonlinear wave-eq} with the nonlinearity $\mathbf{a}_\ell$ for $\ell = 1, 2$.
    If $\Lambda_1 = \Lambda_2$, then 
    \begin{equation*}
        a_{r_k, 1}(x,t,s) = a_{r_k, 2}(x,t,s),\qquad \text{ for a.e. } (x,t)\in D \text{ and all } s\in\R,
    \end{equation*}
    for every $k = 1, \ldots, N$.
\end{thm}

\begin{remark}
    Theorem~\ref{thm: polyhomogeneous potentials}, combined with previous results for the forward problem, also give us a uniqueness result for polynomial nonlinearities with smooth coefficients.
    Let $M\geq 2$ be an integer and $\mathbf{a}(x,t,u)=\sum_{m=2}^Mq_m(x,t)u^m$. If the coefficients $q_m$ are sufficiently smooth, the DN map for small smooth compatible boundary data uniquely determines each $q_m$ almost everywhere in $D$. We return to this at the end of Section~\ref{sec: polyhomogeneous potentials}.
\end{remark}

Our final result
also uniquely identifies the exponents, provided that the corresponding coefficients do not vanish identically
in $D$.
Let
\begin{equation*}
    \mathcal{E}_\ell:= \{ r_{1,\ell},\ldots,r_{N_\ell,\ell}\}, \qquad 0<r_{1,\ell}<\ldots<r_{N_\ell,\ell}
\end{equation*}
be a finite set of exponents for $\ell=1,2$.
Let
\begin{equation}\label{eq: polyhomoganaoues a for exponents}
    \mathbf{a}_\ell(x,t,s) = \sum_{r\in\mathcal{E}_\ell} a_{r,\ell}(x,t,s)
\end{equation}
with $a_{r,\ell}$ as in \eqref{eq: homogeneous terms}, $q_{r,\ell}^\pm\in L^p(\Omega_T)$, and
with the Lipschitz bound \eqref{eq: polyhomogeneous Lipschitz bound} with the sum up to $N_\ell$. This is consistent with the earlier definition of the polyhomogeneous nonlinearity in \eqref{eq: polyhomogeneous a}--\eqref{eq: polyhomogeneous Lipschitz bound}, with the remainder terms $R_{N_\ell, \ell} \equiv 0$ in $\Omega_T$.
\begin{thm}\label{thm: polyhomogeneous exponents}
Let $\mathbf{a}_1$, $\mathbf{a}_2$
be as in \eqref{eq: polyhomoganaoues a for exponents} and every exponent in $\mathcal E_1\cup\mathcal E_2$ satisfies the conditions of Assumption~\ref{assu: cond for a}. Let $\Lambda_\ell$ be the DN-map of \eqref{eq: main nonlinear wave-eq} with the nonlinearity $\mathbf{a}_\ell$ for $\ell = 1, 2$.
If $\Lambda_1 = \Lambda_2$ then
\begin{equation*}
    \mathbf{a}_1(x,t,s)=\mathbf{a}_2(x,t,s) \qquad \text{for a.e. } (x,t)\in D \text{ and all } s\in\R.
\end{equation*}
In particular, if all $a_{r,\ell}\not\equiv 0$ in $D\times\R$, then $\mathcal{E}_1=\mathcal{E}_2$.
\end{thm}

We emphasize that these results are valid in all dimensions $n\geq 1$. Moreover, the proofs use only boundary values that are traces of non-negative (resp. non-positive) plane waves to determine $q^+$ (resp.\ $q^-$). In particular, for nonlinearities such as $q|u|^r u$ or $q u_+^{r+1}$, the coefficient $q$ is uniquely determined by the Dirichlet-to-Neumann map restricted to non-negative boundary values.

\subsection{Organization of the paper}

The structure of this paper is as follows. In Section~\ref{sec: forward problem}, we discuss the forward problem. We give a well-posedness proof and present necessary differentiation properties with proofs. Section~\ref{sec: positively homogeneous} is focused on the inverse problem with a positively homogeneous nonlinearity. In Section~\ref{sec: linearization}, we derive useful integral identities using linearization, and in Section~\ref{sec: recovering q}, we first introduce some preliminary results, including the optimality of the causal set $D$, and finally in Section~\ref{sec: proof of q unique}, we give a proof for Theorem~\ref{thm: uniqueness for one q}. Section~\ref{sec: polyhomogeneous} focuses on the polyhomogeneous nonlinearities. In Section~\ref{sec: polyhomogeneous potentials} we give a proof of Theorem~\ref{thm: polyhomogeneous potentials}, and in Section~\ref{sec: polyhomogeneous exponents}, we give a proof of Theorem~\ref{thm: polyhomogeneous exponents}.

\section{Forward problem}\label{sec: forward problem}

In this section, we prove the well-posedness of the Dirichlet problem of \eqref{eq: main nonlinear wave-eq} for small solutions given small boundary data $f \in H^1_{\kappa, 0}(\Sigma)$ and prove necessary differentiation properties for the mapping $f \mapsto u$. The results in this section assume that the nonlinearity $a$ satisfies the conditions given in Assumption~\ref{assu: cond for a}. The results for the forward problem also hold for polyhomogeneous nonlinearities satisfying \eqref{eq: polyhomogeneous a}--\eqref{eq: polyhomogeneous Lipschitz bound} with the relevant estimates replaced by sums over $k$.

\begin{remark}
    For sufficiently smooth potentials $q$, such as $q \in C^{s}$ with $s > \frac{n + 1}{2}$, the well-posedness of the forward problem can be proved for all \emph{integer} exponents $r \geq 1$, provided the boundary values $f$ are also sufficiently smooth. For the well-posedness result in $\R^{n + 1}$, we refer the reader to \cite[Lemma~1]{lassas_uniqueness_2022}, and for a similar result in Lorentzian manifolds to \cite[Lemma~9]{lassas_stability_2025}.
\end{remark}

We extensively use the Sobolev space $H^1(\Omega)$, defined in the usual way by
\begin{equation*}
    H^1(\Omega) := \{ u \in L^2(\Omega) : \partial_j u \in L^2(\Omega) \text{ for all } j = 1, \ldots, n \},
\end{equation*}
where $\partial_j$ denotes the weak partial derivative. For more theory on Sobolev spaces see, for example, \cite[Chapter 3]{mclean2000strongly}. For functions on the lateral boundary $\Sigma = \partial \Omega \times (0, T)$, we define $H^1(\Sigma)$, adapting the definition of \cite[p. 98]{mclean2000strongly},
with a partition of unity $\{ \phi_j \}$ subordinate to boundary charts $\zeta_j$ of $\partial \Omega$ by
\begin{equation*}
    H^1(\Sigma) := \{ u \in L^2(\Sigma) : (\phi_j u) (x', \zeta_j(x'), t) \in H^1(\R^{n - 1} \times (0, T)) \text{ for every } j \},
\end{equation*}
where $x' \in \R^{n - 1}, t \in (0, T)$.
Later we will also impose compatibility conditions of the form $f|_{t = 0} = 0$ for $f \in H^1(\Sigma)$. Here $f|_{t = 0}$ should be understood as the boundary trace of $f$, denoted by $\gamma_0(f) \in H^{1/2}(\partial \Omega)$, on $\partial \Omega \times \{ 0 \}$. For further details on the trace operator we refer the reader to \cite[pp. 100 -- 106]{mclean2000strongly}.

\subsection{Well-posedness of the forward problem}\label{sec: forward}

Let us first consider a linear initial-boundary value problem
\begin{equation}\label{eq: linear initial-boundary wave-eq}
    \begin{cases}
        \square u = F,  & \text{ in } \Omega_T,\\
        u = f, & \text{ on } \Sigma,\\
        u(x, 0) = \psi_0, \quad \partial_t u (x, 0) = \psi_1, & \text{ in } \Omega.
    \end{cases}
\end{equation}
We use the following result from \cite[Theorem 2.30]{kachalov_inverse_2001}.
(See also \cite[Theorem 2.1]{lasiecka1986non}.)
\begin{thm}\label{thm: linear eq has a solu}
    Let $0 < T < \infty$. Assume that $F \in L^1([0, T]; L^2(\Omega))$, $\psi_0 \in H^1(\Omega)$, $\psi_1 \in L^2(\Omega)$, and $f \in H^1(\Sigma)$. Assume also that the first order compatibility condition $f|_{t = 0} = \psi_0|_{\partial \Omega}$ is satisfied. Then the problem \eqref{eq: linear initial-boundary wave-eq} has a unique solution $u$ that satisfies
    \begin{equation*}
        u \in C([0, T]; H^1(\Omega)) \cap C^1([0, T]; L^2(\Omega)) \quad \text{ and } \quad \partial_\nu u|_\Sigma \in L^2(\Sigma). 
    \end{equation*}
    The dependence of $u$ and $\partial_\nu u|_\Sigma$ on $F, f, \psi_0$ and $\psi_1$ is continuous in the corresponding spaces, and we have the following estimate
    \begin{align}\label{eq: estimate for u in linear wave-eq}
    \begin{split}
        &\Vert u(\cdot, t) \Vert_{H^1(\Omega)} + \Vert \partial_t u(\cdot, t) \Vert_{L^2(\Omega)} + \Vert \partial_\nu u \Vert_{L^2(\Sigma)}\\
        &\leq C_T\bigg( \Vert F \Vert_{L^1([0, T]; L^2(\Omega))} + \Vert \psi_0 \Vert_{H^1(\Omega)}
        + \Vert \psi_1 \Vert_{L^2(\Omega)} + \Vert f \Vert_{H^1(\Sigma)} \bigg)
    \end{split}
    \end{align}
    for all $t \in [0, T]$.
\end{thm}

Let us define the \emph{energy space} $E^1$ (see, e.g., \cite[Definition 3.5]{choquet-bruhat_general_2009}) of functions in $\Omega_T := \Omega \times [0, T] \subset \R^{n+1}$ as
\begin{equation*}
    E^1(\Omega_T) := C([0, T]; H^1(\Omega)) \cap C^1([0, T]; L^2(\Omega)).
\end{equation*}
The space is equipped with the norm
\begin{equation*}
    \Vert u \Vert_{E^1(\Omega_T)} := \sup_{0 < t < T} \left( \Vert u(\cdot, t) \Vert_{H^1(\Omega)} + \Vert \partial_t u(\cdot, t) \Vert_{L^2(\Omega)} \right).
\end{equation*}

We can now adapt estimate \eqref{eq: estimate for u in linear wave-eq} in Theorem \ref{thm: linear eq has a solu} into an energy estimate. Thus, the solution $u$ to \eqref{eq: linear initial-boundary wave-eq} satisfies
\begin{equation*}
    u \in E^1(\Omega_T), \quad \text{ and } \quad \partial_\nu u|_\Sigma \in L^2(\Sigma),
\end{equation*}
and
\begin{align}\label{eq: energy-estimate for u in linear wave-eq}
    \begin{split}
        &\Vert u \Vert_{E^1(\Omega_T)} + \Vert \partial_\nu u \Vert_{L^2(\Sigma)}\\
        &\leq C_T\bigg( \Vert F \Vert_{L^1([0, T]; L^2(\Omega))} + \Vert \psi_0 \Vert_{H^1(\Omega)}
        + \Vert \psi_1 \Vert_{L^2(\Omega)} + \Vert f \Vert_{H^1(\Sigma)} \bigg).
    \end{split}
\end{align}

Using the estimates for the linear wave equation, we can now show that there is a unique small solution to our nonlinear wave equation.
\begin{thm}\label{thm: nonlinear eq has a solu}
    Suppose $a: \Omega_T \times \R \to \R$ is a function satisfying the conditions given in Assumption~\ref{assu: cond for a}.
    There exist $\kappa > 0$ and $\rho > 0$ such that if 
    $f \in H^1_{\kappa, 0}(\Sigma)$
    there is a unique solution to
    \begin{equation}\label{eq: main nonlinear wave eq in forw Thm of uniqueness}
        \begin{cases}
            \square u = -a(x, t, u), & \text{ in } \Omega_T,\\
            u = f, & \text{ on } \Sigma,\\
            u(x, 0) = \partial_t u(x, 0) = 0, &\text{ in } \Omega
        \end{cases}
    \end{equation}
    in the ball
    \begin{equation*}
        \mathbb{B}_\rho (0) := \{u \in E^1(\Omega_T): \Vert u \Vert_{E^1(\Omega_T)} \leq \rho \} \subset E^1(\Omega_T),
    \end{equation*}
    and the solution satisfies
    \begin{equation*}
        \partial_\nu u|_\Sigma \in L^2(\Sigma).
    \end{equation*}
    Moreover, we have the estimate
    \begin{equation}\label{eq: estimate u_E1 < f_H1}
        \Vert u \Vert_{E^1(\Omega_T)} 
        \leq C \Vert f \Vert_{H^1(\Sigma)}, 
    \end{equation}
    where $C$ does not depend on $f$.
\end{thm}

\begin{proof}
    For the proof, we use Banach fixed-point theorem. (See, for example, \cite[Theorem 1.A]{zeidler2012applied}.) In what follows, we rewrite equation~\eqref{eq: main nonlinear wave eq in forw Thm of uniqueness} as a fixed-point equation $\Theta(u) = u$ and show that the operator $\Theta: E^1(\Omega_T) \to E^1(\Omega_T)$ maps the ball $\mathbb{B}_\rho(0)$ into itself and is a contraction on the ball $\mathbb{B}_\rho(0)$.

    Let $F \in L^2(\Omega_T) \hookrightarrow L^1([0, T]; L^2(\Omega))$. Now, according to Theorem \ref{thm: linear eq has a solu}, the linear problem
    \begin{equation}\label{eq: linear boundary wave-eq}
        \begin{cases}
        \square u = F,  & \text{ in } \Omega_T,\\
        u = f, & \text{ on } \Sigma,\\
        u(x, 0) =  \partial_t u (x, 0) = 0, & \text{ in } \Omega.
    \end{cases}
    \end{equation}
    has a unique solution $u \in E^1(\Omega_T)$. Next, let
    \begin{equation*}
        S_f: L^2(\Omega_T) \to E^1(\Omega_T), \quad F \mapsto u
    \end{equation*}
    be the affine source-to-solution mapping that takes $F$ to the corresponding solution $u$ of the linear wave equation \eqref{eq: linear boundary wave-eq} with a fixed $f \in H^1(\Sigma)$ with $f|_{t = 0} = 0$.

    Let $\Theta: E^1(\Omega_T) \to E^1(\Omega_T)$ be a new, nonlinear mapping defined by
    \begin{equation*}
        \Theta(u) = S_f(-a(x, t, u)).
    \end{equation*}
    Let us confirm that $\Theta$ is well defined by checking that $-a(x, t, u) \in L^2(\Omega_T)$ for all $u \in E^1(\Omega_T)$. Now, using the conditions in Assumption~\ref{assu: cond for a} and Hölder's inequality, we get
    \begin{align}\label{eq: a in L^2 estimate first part}
    \begin{split}
        \norm{a(\cdot, \cdot, u)}{L^2(\Omega_T)} &= \bigg( \int_{\Omega_T} \big|a(x, t, u) - a(x, t, 0)\big|^2 \diff x \diff t \bigg)^{1/2}\\ 
        &\leq \bigg( \int_{\Omega_T} \big|b(x, t) |u|^r u\big|^2 \diff x \diff t \bigg)^{1/2} = \norm{b |u|^{r + 1}}{L^2(\Omega_T)}\\
        &\leq \norm{b}{L^p(\Omega_T)} \norm{|u|^{r + 1}}{L^{p^*}(\Omega_T)} = \norm{b}{L^p(\Omega_T)} \norm{u}{L^{p^*(r + 1)}(\Omega_T)}^{r + 1}  
    \end{split}
    \end{align}
    for $p^* \in [2, \infty]$, such that
    \begin{equation}\label{eq: Hölder cond for p and p*}
        \frac{1}{p} + \frac{1}{p^*} = \frac{1}{2} 
        \Leftrightarrow p^* = \frac{2p}{p - 2}.
    \end{equation}
    Next, we use the Sobolev embedding theorem \cite[Theorem 6.2.4.]{grafakos_modern_2009}, which is formulated in $\R^n$. For the smooth bounded domain $\Omega$, there exists a bounded extension operator $H^1(\Omega) \to H^1(\R^n)$, enabling the use of the embedding also in $\Omega$. 
    Hence, by the Sobolev embedding theorem and the continuous embedding $L^{p_2}(\Omega) \hookrightarrow L^{p_1}(\Omega)$ that holds for finite $|\Omega|$ and $p_1 < p_2$, there is a continuous embedding $H^1(\Omega) \hookrightarrow L^{p^*(r+1)}(\Omega)$ if
    \begin{equation}\label{eq: Sobolev cond for p*(r+1)}
        \begin{cases}
            p^*(r+1) \leq \infty &\text{ if } n = 1,\\
            p^*(r+1) < \infty, &\text{ if } n = 2,\\
            p^*(r+1) \leq \frac{2n}{n - 2}, &\text{ if } n \geq 3.
        \end{cases}
    \end{equation}
    Combining \eqref{eq: Hölder cond for p and p*} and \eqref{eq: Sobolev cond for p*(r+1)}, we get the conditions for $r$ and $p$ assumed in Assumption~\ref{assu: cond for a}. Using the continuous embedding $H^1(\Omega) \hookrightarrow L^{p^*(r+1)}(\Omega)$ to \eqref{eq: a in L^2 estimate first part} at a fixed $t\in[0,T]$ and taking the supremum over time, we obtain
    \begin{align}\label{eq: a L2-norm estimate}
    \begin{split}
        \norm{a(\cdot, \cdot&, u)}{L^2(\Omega_T)} \leq \norm{b}{L^p(\Omega_T)} T^{1/p^*} \sup_{t \in [0, T]} \norm{u(\cdot, t)}{L^{p^*(r + 1)}(\Omega)}^{r + 1}\\
        &\leq \norm{b}{L^p(\Omega_T)} T^{1/p^*} \sup_{t \in [0, T]} c \norm{u(\cdot, t)}{H^1(\Omega)}^{r + 1} \leq \widetilde{c} \norm{b}{L^p(\Omega_T)} \norm{u}{E^1(\Omega_T)}^{r + 1}.
    \end{split}
    \end{align}
    Thus, $-a(x, t, u) \in L^2(\Omega_T)$, and the map $\Theta: E^1(\Omega_T) \to E^1(\Omega_T)$ is well-defined. Here, the constant $\widetilde{c}$ depends only on $T$, $\Omega$, $r$, $p$, and $n$.

    Next, we show that $\Theta$ maps the small ball $\mathbb{B}_\rho(0) \subset E^1(\Omega_T)$ to itself if we choose small enough $\kappa$ and $\rho$ and assume $\norm{f}{H^1(\Sigma)} \leq \kappa$. 
    Now, for $u \in \mathbb{B}_\rho (0)$, by the estimates \eqref{eq: energy-estimate for u in linear wave-eq} and \eqref{eq: a L2-norm estimate}, we get
    \begin{align*}
        \norm{\Theta(u)}{E^1(\Omega_T)} &+ \norm{\partial_\nu\Theta(u)}{L^2(\Sigma)} \leq C_T (\norm{a(\cdot, \cdot, u)}{L^2(\Omega_T)} + 0 + 0 + \norm{f}{H^1(\Sigma)})\\
        &\leq C_T (\widetilde{c} \norm{b}{L^p(\Omega_T)} \norm{u}{E^1(\Omega_T)}^{r + 1} + \kappa) \leq \widetilde{C} (\norm{b}{L^p(\Omega_T)} \rho^{r + 1} + \kappa). 
    \end{align*}
    By choosing
    \begin{equation*}
        0 < \rho^r < \frac{1}{1+2 \widetilde{C} \Vert b \Vert_{L^p(\Omega_T)}} =: \rho_1 \text{ and } 0 < \kappa < \frac{\rho}{2 \widetilde{C}},
    \end{equation*}
    we get $\Vert \Theta(u)\Vert_{E^1(\Omega_T)} < \rho$ and thus we have found $\kappa$ and $\rho$ such that $\Theta: \mathbb{B}_\rho(0) \to \mathbb{B}_\rho(0)$. Additionally we have shown that $\partial_\nu \Theta(u)\big|_{\Sigma} \in L^2(\Sigma)$.

    To conclude the proof, let us verify that $\Theta$ is a contraction on the ball $\mathbb{B}_\rho(0)$. Let $u, \widetilde{u} \in \mathbb{B}_\rho (0)$. Now the function $\Theta(u) - \Theta(\widetilde{u}) = S_f(-a(x, t, u)) - S_f(-a(x, t, \widetilde{u})) =: U$ solves
    \begin{equation*}
        \begin{cases}
            \square U = a(x, t, \widetilde{u}) - a(x, t, u), & \text{ in } \Omega_T,\\
            U = 0, & \text{ on } \Sigma,\\
            U(x, 0) = \partial_t U(x, 0) = 0, &\text{ in } \Omega.
        \end{cases}
    \end{equation*}

    Thus, using the conditions for $a$ in Assumption~\ref{assu: cond for a}, the estimate \eqref{eq: energy-estimate for u in linear wave-eq} and Hölder's inequality, we get
    \begin{align}\label{eq: calcu for Theta constraction part 1}
    \begin{split}
        \norm{\Theta(&u) - \Theta(\widetilde{u})}{E^1(\Omega_T)} \leq C_T \norm{a(\cdot, \cdot, \widetilde{u}) - a(\cdot, \cdot, u)}{L^2(\Omega_T)}\\
        &\leq C_T \norm{b(|\widetilde{u}|^r + |u|^r)|\widetilde{u} - u|}{L^2(\Omega_T)}\\
        &\leq C_T \norm{b}{L^p(\Omega_T)} \norm{(|u|^r + |\widetilde{u}|^r)|u - \widetilde{u}|}{L^{p^*}(\Omega_T)}\\
        &\leq C_T \norm{b}{L^p(\Omega_T)} \norm{|u|^r + |\widetilde{u}|^r}{L^{(p^*(r+1))/r}(\Omega_T)} \norm{u - \widetilde{u}}{L^{p^*(r+1)}(\Omega_T)}\\
        &\leq C_T \norm{b}{L^p(\Omega_T)} \left(\norm{u}{L^{p^*(r+1)}(\Omega_T)}^r + \norm{\widetilde{u}}{L^{p^*(r+1)}(\Omega_T)}^r\right) \norm{u - \widetilde{u}}{L^{p^*(r+1)}(\Omega_T)}.
    \end{split}
    \end{align}
    Here, the second use of Hölder's inequality is justified by
    \begin{equation*}
        \frac{p^*(r+1)}{r}, p^*(r+1) \in ]p^*, \infty], \quad \frac{r}{p^*(r+1)} + \frac{1}{p^*(r+1)} = \frac{1}{p^*}. 
    \end{equation*} 
    And, in particular, if $p=2$ then $p^*=\infty$.
    Using the continuous embedding $H^1(\Omega) \hookrightarrow L^{p^*(r+1)}(\Omega)$ again, we get
    \begin{align}\label{eq: calcu for Theta constraction part 2}
    \begin{split}
        \norm{\Theta(&u) - \Theta(\widetilde{u})}{E^1(\Omega_T)}\\
        &\leq C^* \norm{b}{L^p(\Omega_T)} \left(\norm{u}{E^1(\Omega_T)}^r + \norm{\widetilde{u}}{E^1(\Omega_T)}^r\right) \norm{u - \widetilde{u}}{E^1(\Omega_T)}\\
        &\leq C^* \norm{b}{L^p(\Omega_T)} 2 \rho^r \norm{u - \widetilde{u}}{E^1(\Omega_T)}.
    \end{split}
    \end{align}
    Thus by choosing
    \begin{equation*}
        0 < \rho^r < \frac{1}{1+2 C^* \Vert b \Vert_{L^p(\Omega_T)}} := \rho_2,
    \end{equation*}
    we get $\norm{\Theta(u) - \Theta(\widetilde{u})}{E^1(\Omega_T)} \leq k \norm{u - \widetilde{u}}{E^1(\Omega_T)}$, with $0 \leq k := C^* \norm{b}{L^p(\Omega_T)} 2 \rho^r < 1$. 
    Finally, we choose $\rho^r < \min\{\rho_1, \rho_2\}$ and get $\Theta: \mathbb{B}_\rho(0) \to \mathbb{B}_\rho(0)$ is a contraction.

    By the Banach fixed-point theorem, equation \eqref{eq: main nonlinear wave eq in forw Thm of uniqueness} has a unique solution $u \in \mathbb{B}_\rho(0)$ given that the boundary value $f$ is small enough. Moreover, if the Banach fixed-point iteration is started at $u_0 = 0$, then $u_1 = \Theta(0)$ gives a solution to the linear wave equation \eqref{eq: linear boundary wave-eq} with $F = 0$, and by the energy estimate \eqref{eq: energy-estimate for u in linear wave-eq}, we have $\norm{u_1}{E^1(\Omega_T)} \leq C_T \norm{f}{H^1(\Sigma)}$. Using this and the \emph{a priori} error estimate from the Banach fixed-point theorem \cite[Theorem 1.A]{zeidler2012applied}, we get the estimate
    \begin{equation*}
        \norm{u}{E^1(\Omega_T)} \leq \frac{1}{1 - C^* \norm{b}{L^p(\Omega_T)} 2 \rho^r} \norm{u_1}{E^1(\Omega_T)} \leq C \norm{f}{H^1(\Sigma)},
    \end{equation*}
    where $C$ is independent of $f$.
\end{proof}

\subsection{Differentiability}\label{sec: differentiability}

We have now shown that the forward problem is well posed.
For the linearization in Section~\ref{sec: linearization} 
we need derivatives of equation \eqref{eq: main nonlinear wave-eq} with respect to the boundary values $f$ at the origin $f = 0$. 
We now prove the necessary differentiation properties.

Let
\begin{equation*}
    B: H^1_{\kappa, 0}(\Sigma) \to E^1(\Omega_T), \quad f \mapsto u
\end{equation*}
be a map that takes the boundary value $f$ to the corresponding solution of \eqref{eq: main nonlinear wave-eq}. We show that this map is Fr\'echet differentiable in the origin.

Let
\begin{equation}\label{def: mapping A for linear wave v}
    A: \{f \in H^1(\Sigma) : f|_{t = 0} = 0\} \to E^1(\Omega_T), \quad f \mapsto v 
\end{equation}
be the bounded linear map taking the boundary value $f$ to the corresponding solution of the linear wave equation 
\begin{equation}\label{eq: linear wave-eq v}
    \begin{cases}
        \square v = 0, & \text{ in } \Omega_T,\\
        v = f, & \text{ on } \Sigma,\\
        v(x, 0) = \partial_t v(x, 0) = 0, &\text{ in } \Omega.
    \end{cases}
\end{equation}

Let us denote $B(h) =: u_h$ and $A(h) =: v_h$. Now $B(0) \equiv 0$ and thus we know that $B(h) - B(0) - A(h) = u_h - v_h =: W$ satisfies
\begin{equation*}
    \begin{cases}
        \Box W = -a(x, t, u_h), & \text{ in } \Omega_T,\\
        W = 0, & \text{ on } \Sigma,\\
        W(x, 0) = \partial_t W(x, 0) = 0, &\text{ in } \Omega,
    \end{cases}
\end{equation*}
Thus, by the estimates \eqref{eq: energy-estimate for u in linear wave-eq}, \eqref{eq: a L2-norm estimate}, and \eqref{eq: estimate u_E1 < f_H1} we have
\begin{align}\label{eq: limit calcu for frechet der}
\begin{split}
    &\frac{\norm{B(h) - B(0) - A(h)}{E^1(\Omega_T)}}{\norm{h}{H^1(\Sigma)}} = \frac{\norm{W}{E^1(\Omega_T)}}{\norm{h}{H^1(\Sigma)}}\\ &\leq \frac{C(\norm{a(\cdot, \cdot, u_h)}{L^2(\Omega_T)} + 0 + 0 + 0)}{\norm{h}{H^1(\Sigma)}}\\
    &\leq \frac{C \norm{b}{L^p(\Omega_T)} \norm{u_h}{E^1(\Omega_T)}^{r + 1}}{\norm{h}{H^1(\Sigma)}} \leq C \norm{b}{L^p(\Omega_T)} \norm{h}{H^1(\Sigma)}^{r}.
\end{split}
\end{align}
Here the constant $C$ changes line by line, but never depends on $h$.
Thus
\begin{equation*}\label{eq: limit for frechet der}
    \lim_{\norm{h}{H^1(\Sigma)} \to 0} \frac{\norm{B(0 + h) - B(0) - A(h)}{E^1(\Omega_T)}}{\norm{h}{H^1(\Sigma)}} = 0. 
\end{equation*} 
and therefore $A =: DB(0)$ is the Fr\'echet derivative of $B$ at $0$.

We will use small boundary values $\eps f_1 \in H^1_{\kappa, 0}(\Sigma)$ for the nonlinear wave equation \eqref{eq: main nonlinear wave-eq}, and differentiate the equation with respect to the small parameter $\eps$ at $\eps = 0$. The differentiation is justified by the Fr\'echet differentiability of $B$, and we denote the resulting derivative by $\partial_{\eps} u_{\eps}\big|_{\eps=0}$.
This is equivalent to taking the Gateaux directional derivative of the operator $B$ at $0$ in the direction $f_1$, which is simply the Fr\'echet derivative applied to $f_1$. Therefore, $\partial_{\eps} u_{\eps}\big|_{\eps=0} = A(f_1)$. Moreover, from \eqref{eq: limit calcu for frechet der} we get an estimate
\begin{align}\label{eq: estimate for u/eps to v}
\begin{split}
    &\left\Vert \frac{B(\eps f_1)}{\eps} - A(f_1) \right\Vert_{E^1(\Omega_T)} = \norm{f_1}{H^1(\Sigma)} \frac{\norm{B(\eps f_1) - A(\eps f_1)}{E^1(\Omega_T)}}{|\eps| \norm{f_1}{H^1(\Sigma)}}\\
    &= \norm{f_1}{H^1(\Sigma)} \frac{\norm{B(\eps f_1) - B(0) - A(\eps f_1)}{E^1(\Omega_T)}}{\norm{\eps f_1}{H^1(\Sigma)}} \leq C \eps^r \norm{b}{L^p(\Omega_T)} \norm{f_1}{H^1(\Sigma)}^{r+1}
\end{split}
\end{align}
which is useful in what follows. Here we used the fact that $A$ is linear and thus $A(\eps f_1) = \eps A(f_1)$.

\section{Recovering a positively homogeneous nonlinearity}\label{sec: positively homogeneous}

\subsection{Linearization and integral identities}\label{sec: linearization}

In the following, we derive useful integral identities involving some linear waves from our nonlinear wave equation.

In addition to a solution of the linear wave equation \eqref{eq: linear wave-eq v} with zero initial data, we need an auxiliary function that solves a linear wave equation with zero final data. We choose $v_0 \in C^2(\overline{\Omega} \times [0, T])$ so that
\begin{equation}\label{eq: auxiliary wave v0}
    \begin{cases}
        \Box v_0 = 0 &\text{ in } \Omega_T,\\
        v_0(x, T) = \partial_t v_0(x, T) = 0 &\text{ in } \Omega.
    \end{cases}
\end{equation}

The integral identity presented in Proposition~\ref{prop: general int identity} is standard, but its proof requires a little bit of care, because the solutions of the wave equations are only in the class $E^1(\Omega_T) = C([0,T];H^1(\Omega))\cap C^1([0,T];L^2(\Omega))$, meaning that integration by parts cannot be directly applied, because $\nabla u\in C([0,T];L^2(\Omega))$ only and the normal trace $\nu\cdot\nabla u\big|_{\Sigma}$ is not \emph{a priori} well-defined. We give a proof for the integration by parts  in Lemma~\ref{lemma: Green}.

\begin{proposition}\label{prop: general int identity}
    Let $a_1$ and $a_2$ be functions satisfying the conditions given in Assumption~\ref{assu: cond for a}. For $j = 1, 2$, let $u_j$ solve \eqref{eq: main nonlinear wave-eq} with the nonlinearity $a_j$ 
    and let $\Lambda_j$ denote the corresponding DN-map.
    Additionally, let $v_0 \in C^2(\overline{\Omega} \times [0, T])$ satisfy \eqref{eq: auxiliary wave v0}.
    Then, if $\Lambda_1 = \Lambda_2$, the integral identity
    \begin{equation*}
        \int_{\Omega_T} \Big(a_2(x, t, u_2) - a_1(x, t, u_1)\Big) v_0(x, t) \diff x \diff t = 0
    \end{equation*}
    holds.
\end{proposition}

\begin{proof}
    Now $U := u_1 - u_2$ solves
    \begin{equation}
        \begin{cases}
            \Box U = a_2(x, t, u_2) - a_1(x, t, u_1), &\text{ in } \Omega_T,\\
            U = 0, &\text{ on } \Sigma
        \end{cases}
    \end{equation}
    with zero initial values.
    Applying Lemma~\ref{lemma: Green}, we get
    \begin{align*}
        &\int_{\Omega_T} \Big(a_2(x, t, u_2) - a_1(x, t, u_1)\Big) v_0(x, t) \diff x \diff t = - \int_\Sigma \partial_\nu U(x, t) v_0(x, t) \diff \Sigma\\
        &= - \int_\Sigma \Big(\Lambda_1(f)(x, t) - \Lambda_2(f)(x, t)\Big) v_0(x, t) \diff \Sigma.
    \end{align*}
    Then the equality $\Lambda_1 = \Lambda_2$ implies the last integral equals $0$.
\end{proof}

Next, we consider the case of positively homogeneous nonlinearities. A function $a: X \to Y$ is positively homogeneous of degree $k$ if
\begin{equation*}
    a(\lambda u) = \lambda^k a(u) \text{ for every } u \in X \text{ and } \lambda > 0.
\end{equation*}
For positively homogeneous nonlinearities, we achieve an integral identity containing the solution of the linear wave equation by linearizing the integral identity in Proposition~\ref{prop: general int identity}.
\begin{lemma}\label{lemma: int identity with v for pos homog}
    Adopt the notation and assumptions of Proposition~\ref{prop: general int identity}.
    Additionally, let $a_1$ and $a_2$ be positively homogeneous of degree $r + 1$ in the last variable,
    and let $v$ satisfy the linear wave equation~\eqref{eq: linear wave-eq v} with a boundary value $f_1 \in H^1(\Sigma)$ that satisfies the first order compatibility condition $f_1|_{t = 0} = 0$.
    Then, if $\Lambda_1 = \Lambda_2$, the integral identity
    \begin{equation*}
        \int_{\Omega_T} \Big(a_2(x, t, v) - a_1(x, t, v)\Big) v_0(x, t) \diff x\diff t = 0
    \end{equation*}
    holds.
\end{lemma}
\begin{proof}
    Let $0 < \eps < \frac{\kappa}{\norm{f_1}{H^1(\Sigma)}}$ with $\kappa$ as in Theorem~\ref{thm: nonlinear eq has a solu}. Now $f := \eps f_1 \in H^1_{\kappa, 0}(\Sigma)$ and the integral identity in Proposition~\ref{prop: general int identity}, 
    divided
    by $\eps^{r + 1}$, 
    gives
    \begin{align}\label{eq: in int identity for pos homog: 0 = int}
    \begin{split}
        0 &= \frac{1}{\eps^{r + 1}} \int_{\Omega_T} \Big(a_2(x, t, u_2) - a_1(x, t, u_1)\Big) v_0(x, t) \diff x \diff t\\
        &= \int_{\Omega_T} \bigg(a_2\left(x, t, \frac{u_2}{\eps}\right) - a_1\left(x, t, \frac{u_1}{\eps}\right)\bigg) v_0(x, t) \diff x \diff t.
    \end{split}
    \end{align}

    By \eqref{eq: estimate for u/eps to v}, we know that $\frac{u_j}{\eps} \to v$ in $E^1(\Omega_T)$ as $\eps \to 0$. Let us verify that $a_j(\cdot, \cdot, \frac{u_j}{\eps}) \to a_j(\cdot, \cdot, v)$ in $L^2(\Omega_T)$ as $\eps \to 0$. Now by the estimates \eqref{eq: estimate u_E1 < f_H1}, \eqref{eq: estimate for u in linear wave-eq}, and \eqref{eq: estimate for u/eps to v} we have
    \begin{align*}
        &\norm{a_j(\cdot, \cdot, \frac{u_j}{\eps}) - a_j(\cdot, \cdot, v)}{L^2(\Omega_T)}\\
        &\leq C \norm{b}{L^p(\Omega_T)} \left( \left\Vert \frac{u_j}{\eps} \right\Vert^r_{E^1(\Omega_T)} + \norm{v}{E^1(\Omega_T)}^r \right) \left\Vert \frac{u_j}{\eps} - v \right\Vert_{E^1(\Omega_T)}\\
        &\leq C \norm{b}{L^p(\Omega_T)} \left( \norm{f_1}{H^1(\Sigma)}^r + \norm{f_1}{H^1(\Sigma)}^r \right) \cdot \eps^r \norm{b}{L^p(\Omega_T)} \norm{f_1}{H^1(\Sigma)}^{r + 1}\\
        &= C \eps^r \norm{b}{L^p(\Omega_T)}^2 \norm{f_1}{H^1(\Sigma)}^{2r + 1} \to 0 \quad \text{ as } \eps \to 0,
    \end{align*}
    similarly as in  \eqref{eq: calcu for Theta constraction part 1} and \eqref{eq: calcu for Theta constraction part 2}. Here $C$ changes line by line, but is independent of $\eps$. Thus we have $a_j(\cdot, \cdot, \frac{u_j}{\eps}) \to a_j(\cdot, \cdot, v)$ in $L^2(\Omega_T)$ as $\eps \to 0$ and therefore by the Cauchy-Schwarz inequality
    \begin{align}\label{eq: in int identity for pos homog: int to int}
    \begin{split}
        &\int_{\Omega_T} \bigg(a_2\left(x, t, \frac{u_2}{\eps}\right) - a_1\left(x, t, \frac{u_1}{\eps}\right)\bigg) v_0(x, t) \diff x \diff t\\
        &\to \int_{\Omega_T} \Big(a_2(x, t, v) - a_1(x, t, v)\Big) v_0(x, t) \diff x\diff t \quad \text{ as } \eps \to 0.
    \end{split}
    \end{align}
    The claim follows from \eqref{eq: in int identity for pos homog: 0 = int} and \eqref{eq: in int identity for pos homog: int to int}.
\end{proof}

\subsection{Recovering one potential term}\label{sec: recovering q}

In this section, we prove the uniqueness result of Theorem~\ref{thm: uniqueness for one q}. First, we introduce some lemmas regarding the causal set $D$ of Definition~\ref{def: causal set} and discuss the Radon transform and some related results.

Let us introduce some notation and definitions about causality relations in Euclidean space. (See, for example \cite{oneill1983semi}.) For $U\subset \R^{n+1}$, we call 
\begin{equation*}
J^+(U) := \{(x, t)\in \R^{n+1} : |x - y| \leq t - s \text{ for some } (y, s) \in U\}
\end{equation*}
the causal future of $U$. 
A closed set $A \subset \overline{\Omega}_T$ is \emph{a future set} if $J^+(A) \cap \overline{\Omega}_T \subset A$.
The upper cone
\begin{equation}\label{eq: forward invariant sets}
    \{d_\Omega(x) \geq T - t\}\cap\overline{\Omega}_T
\end{equation}
and the set $\overline{\Omega}_T$ with the lower cone removed
\begin{equation*}
    \overline{\Omega}_T \setminus \{ d_\Omega (x) > t \}
\end{equation*}
are both future sets.

The following lemma is the usual finite speed of propagation of waves and the domain of dependence. Since we couldn't locate an exact reference for waves in $E^1$, we give a short proof here.
\begin{lemma}\label{lemma: finite speed}
    Let $A \subset \overline{\Omega}_T$ be a closed future set.
    \begin{enumerate}[label=(\alph*)]
    
        \item Let $F \in L^2(\Omega_T)$ vanish a.e. outside $A$, let $f \in H^1(\Sigma)$ with $f|_{t = 0} = 0$ vanish a.e. outside $A \cap \Sigma$, and let $u \in E^1(\Omega_T)$ be the solution of the linear wave equation \eqref{eq: linear initial-boundary wave-eq} with zero initial data. Then $u = 0$ a.e. outside $A$, and $\partial_\nu u = 0$ a.e. on $\Sigma \setminus A$. 
        
        In particular, if $F$ vanishes a.e. in $\overline{\Omega}_T \cap \{d_\Omega(x) \geq t\}$, then so does $u$.
        
        \item Let $f \in H^1_{\kappa, 0}(\Sigma)$ vanish a.e. outside $A \cap \Sigma$ and let $u$ be the small solution of the nonlinear wave equation \eqref{eq: main nonlinear wave-eq} with $a$ satisfying Assumption~\ref{assu: cond for a}. Then $u = 0$ a.e. outside $A$. 
        
        In particular, $u = 0$ a.e. in $\overline{\Omega}_T \cap \{d_\Omega(x) \geq t\}$ for every $f \in H^1_{\kappa, 0}(\Sigma)$.
        
        \item Let $a_1, a_2$ satisfy Assumption~\ref{assu: cond for a} with the same $b$, and let $a_1(x, t, s) = a_2(x, t, s)$ for a.e. $(x, t) \in \Omega_T \setminus A$ and all $s \in \R$. Then for every $f \in H^1_{\kappa, 0}(\Sigma)$ the small solutions $u_1, u_2 \in \mathbb{B}_\rho(0)$ of \eqref{eq: main nonlinear wave-eq} for $a_1$ and $a_2$ satisfy $u_1 = u_2$ a.e. outside $A$ and $\partial_\nu u_1 = \partial_\nu u_2$ a.e. on $\Sigma \setminus A$.
    \end{enumerate}
\end{lemma}

\begin{proof}

    \begin{enumerate}[label=(\alph*)]
    
        \item This is Lemma~\ref{lemma: domain of dependence}, which is proven in Appendix~\ref{app: auxiliary results}.

        In particular, setting $A = \overline{\Omega}_T \setminus \{ d_\Omega (x) > t \}$ gives that if $F$ vanishes a.e. in $\overline{\Omega}_T \cap \{ d_\Omega (x) > t \}$ then so does $u$. Moreover, the set $\overline{\Omega}_T \cap \{ d_\Omega (x) = t \}$ has Lebesgue measure zero, and thus $u$ vanishes a.e. in $\overline{\Omega}_T \cap \{ d_\Omega (x) \geq t \}$.

        \item Let $\Theta$ be the mapping defined in the proof of Theorem~\ref{thm: nonlinear eq has a solu}. We know that the Banach fixed-point iteration
        \begin{equation*}
            u_0 \in \mathbb{B}_\rho(0), \quad u_{j + 1} = \Theta(u_j), \quad j = 0, 1, \ldots,
        \end{equation*}
        converges to the unique small solution of \eqref{eq: main nonlinear wave-eq} in $E^1(\Omega_T)$.

        The proof of the first statement proceeds by induction. If the Banach fixed-point iteration is started at $u_0 = 0$, we know that $u_1 = \Theta(0)$ gives a solution to the linear wave equation \eqref{eq: linear initial-boundary wave-eq}, with $F = 0$. Since by assumption, also $f$ vanishes a.e. outside $A \cap \Sigma$, then by part (a), we know that $u_1 = 0$ a.e. outside $A$.

        Assume now that $u_j$ vanishes a.e. outside $A$ for some $j \geq 1$.  We show that the claim then holds for the next iteration also. Now $u_{j + 1}$ solves the linear wave equation
        \begin{align*}
            \begin{cases}
                \Box u_{j + 1} = -a(x, t, u_j), &\text{ in } \Omega_T,\\
                u_{j + 1} = f, &\text{ on } \Sigma
            \end{cases}
        \end{align*}
        with zero initial data. By the induction assumption and the conditions given for $a$ in Assumption~\ref{assu: cond for a}(\emph{i}), $a(x, t, u_j)$  vanishes a.e. outside $A$. Therefore, again by part (a), we know that $u_{j + 1}$ vanishes a.e. outside $A$. This concludes the induction.

        We have shown that the claim holds for all iterations of the Banach fixed-point iteration and thus also $u$ vanishes a.e. outside $A$.

        \item Let $z := u_1 - u_2$. Now $z$ solves 
        \begin{equation}\label{eq: z in finite speed Lemma}
            \begin{cases}
                \Box z = a_2(x, t, u_2) - a_1(x, t, u_1), &\text{ in } \Omega_T,\\
                z = 0, &\text{ on } \Sigma
            \end{cases}
        \end{equation}
        with zero initial data. Additionally, let $z_0$ solve the same wave equation, but with the source set to zero in $A$. In other words, $\Box z_0 = \mathbbm{1}_{\Omega_T \setminus A} (a_2(x, t, u_2) - a_1(x, t, u_1) )$ in $\Omega_T$. Now, $\widetilde{z} := z - z_0$ solves the linear wave equation \eqref{eq: linear initial-boundary wave-eq}, with $F = 0$ a.e. outside $A$ and zero initial and boundary data, and thus by part (a) $\widetilde{z} = 0$ a.e. outside $A$. Therefore
        \begin{equation*}
            z = z_0 \text{ a.e. outside } A.
        \end{equation*}

        By the energy estimate \eqref{eq: energy-estimate for u in linear wave-eq} and by the assumption $a_1(x, t, s) = a_2(x, t, s)$ for a.e. $(x, t) \in \Omega_T \setminus A$ and all $s \in \R$, we get
        \begin{align*}
            \norm{z_0}{E^1(\Omega_T)} &\leq C_T \norm{\mathbbm{1}_{\Omega_T \setminus A} (a_2(x, t, u_2) - a_1(x, t, u_1) )}{L^2(\Omega_T)}\\
            &= C_T \norm{\mathbbm{1}_{\Omega_T \setminus A} (a_2(x, t, u_2) - a_2(x, t, u_1) )}{L^2(\Omega_T)}.
        \end{align*}
        Thus, similarly to the estimates in \eqref{eq: calcu for Theta constraction part 1}--\eqref{eq: calcu for Theta constraction part 2}, we get
        \begin{align*}
            \norm{z_0}{E^1(\Omega_T)} &\leq C_T \norm{b}{L^p(\Omega_T)} \bigg( \norm{u_1}{L^{p^* (r + 1)}(\Omega_T)}^r + \norm{u_2}{L^{p^* (r + 1)}(\Omega_T)}^r \bigg) \norm{\mathbbm{1}_{\Omega_T \setminus A} z_0}{L^{p^* (r + 1)}(\Omega_T)}\\
            &\leq C^* \norm{b}{L^p(\Omega_T)} 2 \rho^r \norm{z_0}{L^{p^* (r + 1)}(\Omega_T)} \leq k \norm{z_0}{E^1(\Omega_T)}, \quad \text{ with } 0 \leq k < 1,
        \end{align*}
        which implies $z_0 = 0$ in $\Omega_T$. Thus $z = z_0 = 0$ a.e. outside $A$, i.e.
        \begin{equation}\label{eq: u1 = u2 in finite speed Lemma}
            u_1 = u_2 \text{ a.e. outside } A.
        \end{equation}

        Therefore, by \eqref{eq: u1 = u2 in finite speed Lemma} and the assumption $a_1(x, t, s) = a_2(x, t, s)$ for a.e. $(x, t) \in \Omega_T \setminus A$ and all $s \in \R$, the source of the wave equation~\eqref{eq: z in finite speed Lemma}
        \begin{align*}
            &a_2(x, t, u_2) - a_1(x, t, u_1) = a_2(x, t, u_2) - a_1(x, t, u_2)\\
            =& a_2(x, t, u_2) - a_2(x, t, u_2) = 0 \text{ a.e. outside } A.
        \end{align*}
        Thus, by part (a), we have $\partial_\nu z = 0$ a.e. on $\Sigma \setminus A$ i.e.
        \begin{equation*}
            \partial_\nu u_1 = \partial_\nu u_2 \text{ on } \Sigma \setminus A.
        \end{equation*}
    \end{enumerate}
\end{proof}

The next lemma shows that the DN-map cannot see the coefficients outside $D$.
Here we assume that the nonlinearity satisfies Assumption~\ref{assu: cond for a}, but the results in Lemma~\ref{lemma: finite speed} as well as the optimality result in Lemma~\ref{lemma: causal representative} hold also for polyhomogeneous nonlinearities satisfying \eqref{eq: polyhomogeneous a}--\eqref{eq: polyhomogeneous Lipschitz bound} with the relevant estimates replaced by sums over $k$.
\begin{lemma}\label{lemma: causal representative}
    Let $a$ satisfy Assumption~\ref{assu: cond for a} and let $a_D := \mathbbm{1}_D  a$. Then the DN-maps of $a$ and $a_D$ coincide on $H^1_{\kappa, 0}(\Sigma)$. Consequently, the DN-map determines $a$ at most on $D$.
\end{lemma}

\begin{proof}

    Now $a$ and $a_D$ satisfy Assumption~\ref{assu: cond for a} with the same $b$.

    Let us choose an arbitrary $f \in H^1_{\kappa, 0}(\Sigma)$. Let $\widetilde{a} := \mathbbm{1}_{\Omega_T \setminus \{ d_\Omega(x) \geq t \}} a$ and let $u, u_D, \widetilde{u}$ satisfy the nonlinear wave equation~\eqref{eq: main nonlinear wave-eq} with the nonlinear terms $a, a_D, \widetilde{a}$ respectively and each with the same fixed $f$.

    Now, by part (b) of Lemma~\ref{lemma: finite speed}, we know that $u = 0$ a.e. in the lower cone $\{ d_\Omega (x) \geq t \}$ and by Assumption~\ref{assu: cond for a}(\emph{i}), $a(x, t, 0) = 0$ for almost all $(x, t) \in \Omega_T$. Thus
    \begin{equation*}
        a(x, t, u) = \widetilde{a}(x, t, u) \text{ in } \Omega_T
    \end{equation*}
    and therefore $u$ also solves the wave equation with the nonlinear term $\widetilde{a}$.
    By the uniqueness of the small solutions, we have
    \begin{equation}\label{eq: u = tilde u in causal representative lemma}
        u = \widetilde{u} \text{ in } \Omega_T \text{ and moreover } \partial_\nu u = \partial_\nu \widetilde{u} \text{ on } \Sigma.
    \end{equation}

    On the other hand, we have
    \begin{equation*}
        a_D(x, t, s) = \widetilde{a}(x, t, s) \text{ in } \Omega_T \setminus  \{ d_\Omega(x) \geq T - t \} \text{ and for all } s \in \R.
    \end{equation*}
    The upper cone $\{ d_\Omega(x) \geq T - t \}$ is a future set. Therefore by part (c) of Lemma~\ref{lemma: finite speed} and \eqref{eq: u = tilde u in causal representative lemma},
    \begin{equation*}
        \partial_\nu u_D = \partial_\nu \widetilde{u} = \partial_\nu u \text{ on } \Sigma \setminus \{ d_\Omega(x) \geq T - t \}.
    \end{equation*}
    Moreover, $\Sigma \cap \{ d_\Omega(x) \geq T - t \} = \emptyset$, and thus the normal derivatives coincide on the whole lateral boundary $\Sigma$.

    We have shown that the normal derivatives are the same \emph{for arbitrary} $f \in H^1_{\kappa, 0} (\Sigma)$, and thus the DN-maps of $a$ and $a_D$ coincide.
\end{proof}

Next, we discuss the Radon transform, which is extensively used to prove Theorem~\ref{thm: uniqueness for one q}. For further theory on the Radon transform, we refer the reader for example to \cite{helgason1999radonBook}.

Let $\S^{n-1}=\{x\in\R^n: |x|=1\}$ denote the unit sphere. For $\theta \in \S^{n - 1}, \eta \in \R$, let 
\begin{equation}\label{eq: line sets}
    \Pi_{\theta, \eta} := \{x \in \R^n : x \cdot \theta = \eta\}
\end{equation}
be the hyperplane orthogonal to $\theta$ at a (signed) distance $\eta$ from the origin.
For $G = G(x, t) \in L^p(\R^n \times \R)$ with compact support, we formally define the \emph{partial Radon transform} of $G$ in its spatial variable $x$ as
\begin{equation}\label{def:Radon_transform}
    \radonR(G)(t_0,\theta,\eta) = \int_{\Pi_{\theta, \eta}} G(x, t_0) \diff S_x = \int_{\theta^{\perp}} G(\eta \theta + y, t_0) \diff S_y, 
\end{equation}
for $\theta \in \S^{n-1}, t_0, \eta \in \R$, whenever the integral converges. Here and throughout, $\theta^{\perp}$ denotes the set of vectors that are orthogonal to $\theta$. 
With Lemma~\ref{lemma: RG with a fixed theta in Lp}, we show that $\radonR: \{ G \in L^p(\R^{n + 1}) : G \text{ compactly supported} \} \to L^1(\R \times \S^{n - 1} \times \R)$ is well defined. 
\begin{lemma}\label{lemma: RG with a fixed theta in Lp}
    Let $1 \leq p \leq \infty$ and $G \in L^p(\R^{n + 1})$ with $\supp(G) \subset \mathbb{B}_R(0) \times [0, T]$ for some $R > 0$. Then $\radonR(G)$ is jointly measurable on $\R \times \S^{n-1} \times \R$, and for every $\theta \in \S^{n-1}$
    \begin{equation*}
        \norm{\radonR(G)(\cdot, \theta, \cdot)}{L^1(\R \times \R)} \leq \norm{G}{L^1(\R^{n+1})} \leq C \norm{G}{L^p(\R^{n+1})}.
    \end{equation*}
    In particular, $\radonR(G) \in L^1(\R \times \S^{n-1} \times \R)$.
\end{lemma}
\begin{proof}
    Since $G\in L^p(\R^{n+1})$ is compactly supported, by H\"older's inequality $G \in L^1(\R^{n+1})$, and we may take $G$ Borel measurable. Let $e_n$ be the $n$-th basis vector of $\R^n$. For $\theta \neq e_n$ let $H_\theta=\mathrm{Id}-2\frac{(e_n-\theta)(e_n-\theta)^{\mathrm T}}{|e_n-\theta|^2}$ be the Householder reflection across the hyperplane orthogonal to $e_n - \theta$, and for $\theta=e_n$ we set $H_{e_n}=\mathrm{Id}$.
    Then $\theta \mapsto H_\theta:\S^{n-1}\to O(n)$ is Borel, $H_\theta e_n = \theta$, and $y \mapsto H_\theta(y, 0)$ is a linear isometry from $\R^{n-1}$ onto $\theta^\perp$. Hence $(t, \theta, \eta, y) \mapsto G(\eta\theta + H_\theta(y, 0), t)$ is Borel, and by Tonelli's theorem $\radonR(|G|)(t, \theta, \eta) = \int_{\R^{n-1}} |G(\eta\theta + H_\theta(y, 0), t)| \diff y$ is jointly measurable with values in $[0,\infty]$. For fixed $\theta$, the map $(\eta, y) \mapsto \eta\theta + H_\theta(y, 0)$ is a linear isometry of $\R^n$, so
    \begin{equation*}
        \int_\R \int_\R \radonR(|G|)(t, \theta, \eta) \diff \eta \diff t = \int_\R \int_{\R^n} |G(x, t)| \diff x \diff t = \norm{G}{L^1(\R^{n+1})}.
    \end{equation*}
    In particular, for every $\theta$ the function $\radonR(|G|)(\cdot, \theta, \cdot)$ is finite almost everywhere, and since the identity is uniform in $\theta \in \S^{n-1}$, we have $\radonR(|G|) \in L^1(\R \times \S^{n-1} \times \R)$. Wherever $\radonR(|G|)$ is finite, $\radonR(G)$ is defined and $|\radonR(G)| \leq \radonR(|G|)$, and by Fubini's theorem $\radonR(G)$ is jointly measurable. This gives the estimate for every $\theta$ and the last claim.
\end{proof}

By \cite[Theorem 8.15]{folland_real_1999}, we have the following approximation property of Gaussians.
\begin{proposition}\label{thm: e conv G to G}
    Let $G \in L^p(\R^n), 1 \leq p \leq \infty$. Then
    \begin{equation*}
        \left( \left( \frac{\tau}{\pi} \right)^{n/2} e^{-\tau|\cdot|^2}*G \right) (z) \longrightarrow G (z) \quad \text{ as } \tau \to \infty
    \end{equation*}
    for almost every $z \in \R^n$.
\end{proposition}

\begin{lemma}\label{thm: int G e to RG}
    Let $G \in L^p(\R^{n + 1}), 1 \leq p \leq \infty$ be compactly supported and $\theta \in \S^{n - 1}$. Then
    \begin{align*}
        \frac{\tau}{\pi} \int_{\R} \int_{\R^n} G(x, t) \e^{-\tau((x \cdot \theta - \eta)^2 + (t - t_0)^2)} \diff x \diff t \to \radonR (G)(t_0, \theta, \eta) \quad \text{ as } \tau \to \infty
    \end{align*}
    for almost every $t_0, \eta \in \R$.
\end{lemma}
\begin{proof}
    In this proof, we use Fubini's theorem repeatedly to change the order of integration. It is justified by the following. Since $|G(x, t) \e^{-\tau((x \cdot \theta - \eta)^2 + (t - t_0)^2)}| \leq |G(x, t)|$ for all $(x, t) \in \R^{n + 1}$ and $G \in L^1(\R^{n + 1})$, it follows that $G(x, t) \e^{-\tau((x \cdot \theta - \eta)^2 + (t - t_0)^2)} \in L^1(\R^{n + 1})$. Similarly, according to Lemma~\ref{lemma: RG with a fixed theta in Lp}, we have $\radonR (G)(\cdot, \theta, \cdot) \in L^1(\R^2)$, and it follows that $\e^{-\tau((\sigma - \eta)^2 + (t - t_0)^2)} \radonR (G)(t, \theta, \sigma) \in L^1(\R^2)$.

    We can write any $x \in \R^n$ as
    \begin{equation*}
        x = \sigma \theta + y, \quad \text{ where } \sigma = x \cdot \theta, y \in \theta^{\perp}
    \end{equation*}
    By making a change of variables $x \to (y, \sigma)$ with $\diff x = \diff S_y \diff \sigma$ we get
    \begin{align}\label{eq: calcu in Lemma int G e to RG}
    \begin{split}
        &\frac{\tau}{\pi} \int_{\R} \int_{\R^n} G(x, t) \e^{-\tau((x \cdot \theta - \eta)^2 + (t - t_0)^2)} \diff x\diff t\\
        = &\frac{\tau}{\pi} \int_{\R} \int_{\R} \int_{y \in \theta^{\perp}} G(\sigma \theta + y, t) \e^{-\tau(((\sigma \theta + y) \cdot \theta - \eta)^2 + (t - t_0)^2)} \diff S_y \diff \sigma \diff t\\
        = &\frac{\tau}{\pi} \int_{\R} \int_{\R} \e^{-\tau((\sigma - \eta)^2 + (t - t_0)^2)} \left( \int_{y \in \theta^{\perp}} G(\sigma \theta + y, t) \diff S_y \right) \diff \sigma \diff t\\
        = &\frac{\tau}{\pi} \int_{\R^2} \e^{-\tau((\sigma - \eta)^2 + (t - t_0)^2)} \radonR (G)(t, \theta, \sigma) \diff \sigma \diff t\\
        = &\left( \frac{\tau}{\pi} \e^{-\tau |\cdot|^2} * \radonR (G) (\cdot, \theta, \cdot) \right)(t_0, \eta)
    \end{split}
    \end{align}
    for almost every $t_0, \eta \in \R$.
    Continuing \eqref{eq: calcu in Lemma int G e to RG}, using Proposition~\ref{thm: e conv G to G} on $\radonR (G) (\cdot, \theta, \cdot) \in L^1(\R^2)$, we get
    \begin{align*}
        \frac{\tau}{\pi} \int_{\R} \int_{\R^n} G(x, t) \e^{-\tau((x \cdot \theta - \eta)^2 + (t - t_0)^2)} \diff x\diff t \to \radonR (G)(t_0, \theta, \eta) \quad \text{ as } \tau \to \infty
    \end{align*}
    for almost every $t_0, \eta \in \R$.
\end{proof}

We require a version of Helgason's support theorem \cite[Chapter~I, Theorem~2.6]{helgason1999radonBook} for $L^1$ functions. Helgason's book includes a relevant result for distributions in \cite[Chapter~I, Theorem~5.4]{helgason1999radonBook}, but it is stated only for distributions supported in a ball. Instead, we will use a more general result for distributions by Boman and Quinto \cite[Theorem 2.1]{boman_quinto_1987}.

For a compact convex set $C \subset \R^n$, we denote $d_C(x) := \dist(x, \partial C)$, as in the definition of the causal set D (Definition~\ref{def: causal set}). For $d > 0$, let
\begin{equation}\label{def: inner parallel set}
    K_d(C) := \{x \in C : \overline{\mathbb{B}_d(x)} \subset C\} = \{x \in C : d_C(x) \geq d\}.
\end{equation}

Let
\begin{equation*}
    m_C(\theta) := \min_{x \in C} x \cdot \theta, \qquad M_C(\theta) := \max_{x \in C} x \cdot \theta, \qquad \theta \in \S^{n-1}.
\end{equation*}
These are continuous functions of $\theta$ and $m_C(-\theta) = -M_C(\theta)$. 
Finally, let 
\begin{equation*}
    h_C(\theta, \eta) := \eta - m_C(\theta)
\end{equation*}
be the signed distance from the hyperplane $\Pi_{\theta, \eta}=\{x\cdot\theta=\eta\}$ to the supporting hyperplane $\{x \cdot \theta = m_C(\theta)\}$ of $\overline{C}$. In what follows, when we omit the time parameter $t_0$ and write $\radonR(\theta, \eta)$, it is understood that $t_0$ is fixed.

\begin{proposition}[Support theorem for $L^1$ functions]\label{prop: support theorem L1}
    Let $F \in L^1(\R^n)$, $n\geq 2$, vanish outside a compact convex set $C\subset\R^n$ and let $d > 0$. Assume that for a.e. $\theta \in \S^{n-1}$ we have $\radonR (F)(\theta, \eta) = 0$ for a.e. $\eta \in \R$ with $\min(\eta - m_C(\theta), M_C(\theta) - \eta) < d$. Then $F = 0$ a.e. in $\{x \in C : d_C(x) < d\}=C\setminus K_d(C)$.
\end{proposition}
\noindent We have placed a proof using \cite[Chapter~I, Proposition~5.8]
{helgason1999radonBook} and \cite{boman_quinto_1987} in  Appendix~\ref{app: auxiliary results}.

\begin{remark}
    Because of the symmetry $h_C(-\theta, -\eta) = M_C(\theta) - \eta$, a sufficient condition for Proposition~\ref{prop: support theorem L1} is to assume that for a.e. $\theta \in \S^{n - 1}$ we have $\radonR (F) (\theta, \eta) = 0$ for a.e. $\eta \in \R$ with
    \begin{equation*}
        h_C(\theta, \eta) < d.
    \end{equation*}
\end{remark}

Next, we define an admissible set of parameter tuples for the partial Radon transform. We consider the reconstruction of the Radon transform of the potential for these parameter tuples later in the proof of Theorem~\ref{thm: uniqueness for one q}. As in the definition of the causal set D, we denote $d(t) := \min(t, T - t)$.
\begin{definition}[Admissible set]\label{def: admissible set}
    We define the \emph{set of admissible parameter tuples} by
    \begin{equation*}
        W := \{ (t_0, \theta, \eta) \in (0, T) \times \S^{n - 1} \times \R : h_\Omega(\theta, \eta) < d(t_0) \}.
    \end{equation*}
    Moreover, for a fixed $\theta \in \S^{n - 1}$, we denote the set of admissible $(t_0, \eta)$-pairs by 
    \begin{equation*}
        W_\theta := \{(t_0, \eta) \in (0, T) \times \R : (t_0, \theta, \eta) \in W\}.
    \end{equation*}
    Similarly, for a fixed $t_0 \in (0, T)$, we denote
    \begin{equation*}
        W_{t_0} := \{(\theta, \eta) \in \S^{n - 1} \times \R : (t_0, \theta, \eta) \in W\}.
    \end{equation*}
\end{definition}

Intuitively, the set of admissible parameters contains those parameters that define the surfaces $\Pi_{\theta,\eta}$ at a fixed time $t_0$ that can be reached by planewaves sent from the lateral boundary $\Sigma$.

\subsubsection{Proof of Theorem~\ref{thm: uniqueness for one q}}\label{sec: proof of q unique}

\begin{proof}[Proof of Theorem~\ref{thm: uniqueness for one q}]
    Let $\eps > 0$ and $\tau \geq 1$.
    In addition, let $\alpha > 0$ and let $\chi_{\alpha} \in C^{\infty}_c$ be a smooth, nonnegative cutoff function, equal to $1$ in a small neighborhood of the origin and supported in $[-\alpha, \alpha]$. (We set further constraints for $\alpha$ later.)
    Let us choose an arbitrary $\theta \in \S^{n - 1}$. Fix $(\widetilde{t_0}, \widetilde{\eta}) \in W_\theta$ and let $(t_0, \eta) \in \R^2$.

    We set
    \begin{equation*}
        v = \chi_{\alpha}((x \cdot \theta - \widetilde{\eta}) - (t - \widetilde{t_0})) \tau^{\frac{1}{2(r + 1)}} \e^{-\frac{\tau}{2(r + 1)}((x \cdot \theta - \eta) - (t - t_0))^2}
    \end{equation*}
    and $f_1=v\big|_{\Sigma}$. Now $v$ satisfies $\Box v = 0$ in $\R^{n + 1}$. In what follows, we choose $\alpha$ so that $v$ satisfies the linear wave equation~\eqref{eq: linear wave-eq v}. We use $f = \eps f_1$ as the boundary value of the nonlinear wave equation. Additionally, we set
    \begin{equation*}
        v_0 = \chi_{\alpha}(-(x \cdot \theta - \widetilde{\eta}) - (t - \widetilde{t_0})) \frac{\tau^{\frac{1}{2}}}{\pi} \e^{-\frac{\tau}{2}(-(x \cdot \theta - \eta) - (t - t_0))^2}.
    \end{equation*}
    as an auxiliary wave $v_0 \in C^2(\Omega_T)$.

    Let us choose $\alpha$ so that $f, v, v_0$ satisfy the compatibility conditions $f\big|_{t = 0} = 0$, $v\big|_{t=0} = \partial_t v\big|_{t=0} = 0$, and $v_0\big|_{t = T} = \partial_t v_0\big|_{t = T} = 0$ on $\Omega$. For $t \leq 0$ we have
    \begin{equation*}
        (x \cdot \theta - \widetilde{\eta}) - (t - \widetilde{t_0}) \geq \widetilde{t_0} - (\widetilde{\eta} - m_\Omega(\theta)) := \lambda_1.
    \end{equation*}
    Here $\lambda_1$ is strictly positive, because we have $\widetilde{\eta} - m_\Omega(\theta) = h_\Omega(\theta, \widetilde{\eta}) < d(\widetilde{t_0}) \leq \widetilde{t_0}$. Thus
    \begin{equation*}
        | (x \cdot \theta - \widetilde{\eta}) - (t - \widetilde{t_0}) | \geq \lambda_1 > 0 \text{ for } t \leq 0 
    \end{equation*}
    and by setting $\alpha < \lambda_1$, we have $f$ and $v$ vanishing at $t = 0$. Furthermore for $t \geq T$ we have
    \begin{equation*}
        -(x \cdot \theta - \widetilde{\eta}) - (t - \widetilde{t_0}) \leq M_\Omega(-\theta) + \widetilde{\eta} - (T - \widetilde{t_0}) = (\widetilde{\eta} - m_\Omega(\theta)) - (T - \widetilde{t_0}) := \lambda_2
    \end{equation*}
    where $\lambda_2$ is strictly negative, because $\widetilde{\eta} - m_\Omega(\theta) = h_\Omega(\theta, \widetilde{\eta}) < d(\widetilde{t_0}) \leq T - \widetilde{t_0}$. Thus
    \begin{equation*}
        | -(x \cdot \theta - \widetilde{\eta}) - (t - \widetilde{t_0}) | \geq - \lambda_2 > 0 \text{ for } t \geq T
    \end{equation*}
    and by setting $\alpha < -\lambda_2$ we have $v_0$ vanishing at $t = T$. Therefore, we choose $\alpha < \min(\lambda_1, -\lambda_2)$ and all the necessary compatibility conditions hold. Also, $v$ satisfies \eqref{eq: linear wave-eq v} with the boundary value $f_1$.

    Let us set
    \begin{equation*}
        \mathbf{G} =
        \begin{cases}
            q_2 - q_1, &\text{in } \Omega_T,\\
            0, &\text{in }\R^{n+1}\setminus\Omega_T. 
        \end{cases}
    \end{equation*}
    Since $q_1, q_2 \in L^p(\Omega_T)$, it follows that $\mathbf{G} \in L^p(\R^{n + 1})$. Also, $\supp(\mathbf{G}) \subset \overline{\Omega_T}$ is compact.

    Since the mapping $u \mapsto q |u|^r u$ is positively homogeneous of degree $r + 1$, we can apply Lemma~\ref{lemma: int identity with v for pos homog}. As $\chi_\alpha\geq 0$ and the wave $v\geq0$, we have $q_j|v|^rv=q_jv^{r+1}$ and hence Lemma~\ref{lemma: int identity with v for pos homog} implies
    \begin{equation}\label{eq: int G vrvv0 = 0}
        \int_{\Omega_T} \mathbf{G} v^{r+1} v_0 \diff x \diff t = 0.
    \end{equation}

    We now have
    \begin{equation*}
        v^{r+1} v_0 = \chi_\alpha((x \cdot \theta - \widetilde{\eta}) - (t - \widetilde{t_0}))^{r + 1} \chi_\alpha(-(x \cdot \theta - \widetilde{\eta}) - (t - \widetilde{t_0})) \frac{\tau}{\pi} \e^{-\tau ((x \cdot \theta - \eta)^2 + (t - t_0)^2)}.
    \end{equation*}
    Let us set
    \begin{align*}
        \widetilde{\mathbf{G}}(x, t) = 
        \mathbf{G}(x, t) \chi_\alpha((x \cdot \theta - \widetilde{\eta}) - (t - \widetilde{t_0}))^{r + 1} \chi_\alpha(-(x \cdot \theta - \widetilde{\eta}) - (t - \widetilde{t_0}))
    \end{align*}
    Now $\mathbf{G} v^{r+1} v_0 = \frac{\tau}{\pi} \widetilde{\mathbf{G}} \e^{-\tau ((x \cdot \theta - \eta)^2 + (t - t_0)^2)}$ and continuing \eqref{eq: int G vrvv0 = 0} and using Lemma~\ref{thm: int G e to RG}, we get
    \begin{align}\label{eq: int G e to RG}
    \begin{split}
        0 &= \frac{\tau}{\pi} \int_{\Omega_T} \widetilde{\mathbf{G}}(x, t) \e^{-\tau((x \cdot \theta - \eta)^2 + (t - t_0)^2)} \diff x\diff t\\
        &= \frac{\tau}{\pi} \int_{\R} \int_{\R^n} \widetilde{\mathbf{G}}(x, t) \e^{-\tau((x \cdot \theta - \eta)^2 + (t - t_0)^2)} \diff x\diff t\\
        &\to \radonR (\widetilde{\mathbf{G}})(t_0, \theta, \eta) \quad \text{ as } \tau \to \infty
    \end{split}
    \end{align}
    for almost every $t_0, \eta \in \R$. 
    Recall that $\chi_{\alpha}$ is $1$ in a small neighborhood of the origin. Thus $\chi_\alpha((x \cdot \theta - \widetilde{\eta}) - (t - \widetilde{t_0})) = \chi_\alpha(-(x \cdot \theta - \widetilde{\eta}) - (t - \widetilde{t_0})) = 1$ in a neighborhood of $\{ (x, t) \in \R^{n + 1} : x \cdot \theta = \widetilde{\eta}, t = \widetilde{t_0} \}$. Therefore, the point $(\widetilde{t_0}, \widetilde{\eta})$ has a neighborhood $U_{(\widetilde{t_0}, \widetilde{\eta})}$ for which
    \begin{align}\label{eq: R tildeG = R G}
    \begin{split}
        &\radonR (\widetilde{\mathbf{G}})(t_0, \theta, \eta)\\ 
        &=  \int_{x\cdot \theta =\eta} \mathbf{G}(x, t_0) \chi_\alpha((x \cdot \theta - \widetilde{\eta}) - (t_0 - \widetilde{t_0}))^{r + 1} \chi_\alpha(-(x \cdot \theta - \widetilde{\eta}) - (t_0 - \widetilde{t_0})) \diff S_x\\
        &= \int_{x\cdot \theta =\eta} \mathbf{G}(x, t_0) \diff S_x = \radonR (\mathbf{G})(t_0, \theta, \eta) \quad \text{ for a.e. } (t_0, \eta) \in U_{(\widetilde{t_0}, \widetilde{\eta})}.
    \end{split}
    \end{align}
    To move from a neighbourhood of $(\widetilde{t_0}, \widetilde{\eta})$ to all of $W_\theta$, note that $W_\theta \subset \R^2$ is second countable and can therefore be covered by a countable number of the sets $U_{(\widetilde{t_0}, \widetilde{\eta})}$. 
    Hence, combining \eqref{eq: int G e to RG} and \eqref{eq: R tildeG = R G} and taking a countable union over the sets $U_{(\widetilde{t_0}, \widetilde{\eta})}$, we have \emph{for all} $\theta \in \S^{n - 1}$,
    \begin{equation}\label{eq: RG = 0 for all theta a.e. t eta in W}
        \radonR (\mathbf{G})(t_0, \theta, \eta) = 0 \text{ for a.e. } (t_0, \eta) \in W_\theta.
    \end{equation}
    By Lemma~\ref{lemma: RG with a fixed theta in Lp}, we have $\radonR(\mathbf{G}) \in L^1(\R \times \S^{n - 1} \times \R)$. Therefore we can use Fubini's theorem and \eqref{eq: RG = 0 for all theta a.e. t eta in W} to obtain 
    \begin{equation*}
        \int_0^T \left( \int_{W_{t_0}} |\radonR (\mathbf{G}) (t_0, \theta, \eta)| \diff \theta \diff \eta \right) \diff t_0
        = \int_{\S^{n - 1}} \left( \int_{W_\theta} |\radonR (\mathbf{G}) (t_0, \theta, \eta)| \diff t_0 \diff \eta \right) \diff \theta  = 0.
    \end{equation*}
    Thus for almost all $t_0 \in (0, T)$, we have
    \begin{equation*}
        \radonR (\mathbf{G})(t_0, \theta, \eta) = 0 \text{ for a.e. } \theta, \eta \text{ with } h_\Omega(\theta, \eta) < d(t_0).
    \end{equation*}
    Here we used the definition of the admissible set (Definition~\ref{def: admissible set}).

    If $n=1$, then $\theta=\pm 1$ and $\radonR(\mathbf{G})(t_0,\pm1,\eta)=\mathbf{G}(\pm\eta,t_0)=0$ a.e. on $W_{\pm1}$. For $\Omega=(a,b)$ this is $\mathbf{G}(\cdot,t_0)=0$ a.e. on $(a,a+d(t_0))\cup (b-d(t_0),b)$. Thus $\mathbf{G}=0$ a.e. on $D$ and we are done.
    
    In dimensions $n\geq 2$ we may use the support theorem in Proposition~\ref{prop: support theorem L1} to deduce for a.e. $t_0 \in (0, T)$
    \begin{equation*}
        \mathbf{G}(x_0, t_0) = 0 \text{ for a.e. } x_0 \text{ s.t. } d_\Omega(x_0) < d(t_0) 
    \end{equation*}
    and thus 
    $q_1 = q_2$ a.e. in the causal set $D$.
\end{proof}

The same argument determines both coefficients of a positively homogeneous nonlinearity of degree $r+1$. Indeed, let
\begin{equation*}          a_j(x,t,s)=q_j^+(x,t)s_+^{r+1}-q_j^-(x,t)s_-^{r+1},\qquad j=1,2,
\end{equation*}
under the hypotheses on $p$ and $r$ in Theorem~1, with $q_j^\pm\in L^p(\Omega_T)$. Suppose that $\Lambda_1=\Lambda_2$. The wave $v$ used in the proof is nonnegative. Applying Lemma~1 first to $v$ and then to $-v$, with the same $v_0$, gives
\begin{equation*}
    \int_{\Omega_T}(q_2^\pm-q_1^\pm)\,v^{r+1}v_0\,dx\,dt=0
\end{equation*}
for each sign. The Radon transform argument in the proof now yields $q_1^+=q_2^+$ and $q_1^-=q_2^-$ almost everywhere in $D$.

\section{Recovering a polyhomogeneous nonlinearity}\label{sec: polyhomogeneous}

In this section, we prove Theorems~\ref{thm: polyhomogeneous potentials} and \ref{thm: polyhomogeneous exponents} that consider the recovery of a polyhomogeneous nonlinearity. Under \eqref{eq: polyhomogeneous Lipschitz bound}, the proofs of Theorem~\ref{thm: nonlinear eq has a solu} and estimates of Sections~\ref{sec: forward}--\ref{sec: differentiability} apply, with the estimates \eqref{eq: a L2-norm estimate} and \eqref{eq: calcu for Theta constraction part 2} replaced by finite sums over $k$ of the corresponding terms. 
Thus, there exist $\kappa, \rho > 0$ such that for $f \in H^1_{\kappa, 0}(\Sigma)$ there is a unique small solution $u_\ell \in \mathbb{B}_\rho(0)$ to 
the nonlinear wave equation \eqref{eq: main nonlinear wave-eq} with a polyhomogeneous nonlinearity $a_\ell$ that satisfies the conditions in \eqref{eq: polyhomogeneous a}--\eqref{eq: polyhomogeneous Lipschitz bound}. Also, Lemma~\ref{lemma: causal representative}, which shows that the causal set $D$ is optimal for solving the inverse problems, holds for polyhomogeneous nonlinearities.

\subsection{Recovering the potentials}\label{sec: polyhomogeneous potentials}

Let us give some useful estimates for the polyhomogeneous nonlinearity $\mathbf{a}_\ell$.
Let $r$ satisfy Assumption~\ref{assu: cond for a}, let $q^\pm\in L^p(\Omega_T)$, and denote $g(x,t,s)=q^+(x,t)s_+^{r+1}-q^-(x,t)s_-^{r+1}$. Then $g$ satisfies Assumption~\ref{assu: cond for a} with $b=(r+1)(|q^+|+|q^-|)$, and the computation \eqref{eq: calcu for Theta constraction part 1}--\eqref{eq: calcu for Theta constraction part 2} gives
\begin{align}\label{eq: E1}
\begin{split}
    &\norm{g(\cdot,\cdot,u) - g(\cdot,\cdot,\widetilde{u}) }{L^2(\Omega_T)}\\
    &\leq C \left(\norm{q^+}{L^p(\Omega_T)}+\norm{q^-}{L^p(\Omega_T)}\right) \big( \norm{u}{E^1(\Omega_T)}^r + \norm{\widetilde{u}}{E^1(\Omega_T)}^r \big) \norm{u - \widetilde{u}}{E^1(\Omega_T)}.
\end{split}
\end{align}
It also follows that
\begin{equation}\label{eq: nonlinear difference}
    \norm{\mathbf{a}_\ell(\cdot, \cdot, u) - \mathbf{a}_\ell(\cdot, \cdot, \widetilde{u})}{L^2(\Omega_T)}
    \leq
    C\Vert b\Vert_{L^p(\Omega_T)} 
    \sum_{k = 1}^{N+1} 
    \big( \Vert u\Vert_{E^1(\Omega_T)}^{r_k} + \Vert \widetilde{u}\Vert_{E^1(\Omega_T)}^{r_k} \big) \Vert u-\widetilde{u}\Vert_{E^1(\Omega_T)}.
\end{equation}

Fix an $f_1 \in H^1(\Sigma)$ with $f_1|_{t = 0} = 0$ and let $v$ be the solution of \eqref{eq: linear wave-eq v} with the boundary value $f_1$. Let $0 < \eps < \min\{ \frac{\kappa}{\norm{f_1}{H^1(\Sigma)}}, 1 \}$ with $\kappa$ as in Theorem~\ref{thm: nonlinear eq has a solu}, and let $u_\ell$ be the solution of \eqref{eq: main nonlinear wave-eq} with the polyhomogeneous nonlinearity $a_\ell$ and the boundary value $\eps f_1$.
Then, by \eqref{eq: estimate u_E1 < f_H1}, \eqref{eq: limit calcu for frechet der}--\eqref{eq: estimate for u/eps to v} and \eqref{eq: a L2-norm estimate},
\begin{equation}\label{eq: E2}
\begin{aligned}
    &\norm{u_\ell}{E^1(\Omega_T)} \leq C \eps,\\
    &\norm{u_\ell - \eps v}{E^1(\Omega_T)} \leq C \eps^{r_1 + 1}, \\
    &\norm{R_{N, \ell}(x, t, u_\ell)}{L^2(\Omega_T)} \leq C \eps^{r_{N+1} + 1},
\end{aligned}
\end{equation}
where the middle inequality is justified by
\begin{equation*}
    \norm{\mathbf{a}_\ell(x, t, u_\ell)}{L^2(\Omega_T)} \leq C \sum_{k \leq N+1} \eps^{r_k + 1} \leq C \eps^{r_1 + 1},\quad \text{ for } 0 < \eps\leq 1
\end{equation*}
and the last by \eqref{eq: remainder bound} and a similar calculation to \eqref{eq: a L2-norm estimate}. Here $C$ differs from line to line but never depends on $\eps$.

\begin{proof}[Proof of Theorem~\ref{thm: polyhomogeneous potentials}]
    From Lemma~\ref{lemma: causal representative} we know that it suffices to consider the region $D\subset \Omega_T$ from \eqref{eq: causal set D}, and we may replace $\mathbf{a}_\ell$ by $\mathbbm{1}_D \mathbf{a}_\ell$ and the DN-maps are unchanged. 
    Thus we will assume that $q_{r_k, \ell}^\pm = \mathbbm{1}_D q_{r_k, \ell}^\pm$ and $R_{N, \ell} = \mathbbm{1}_D R_{N, \ell}$.

    As before, let $\mathbf{G}_k^\pm := q_{r_k, 2}^\pm - q_{r_k, 1}^\pm$ and extend all coefficients by zero outside $\Omega_T$. Let
    \begin{equation*}
        H_k(x,t,s):= a_{r_k,2}(x,t,s)-a_{r_k,1}(x,t,s) =\mathbf{G}_k^+ s_+^{r_k+1}-\mathbf{G}_k^- s_-^{r_k+1}.
    \end{equation*}

    We proceed by induction. Let $1 \leq k \leq N$ and suppose $q_{r_j, 1}^\pm = q_{r_j, 2}^\pm$ a.e. in $\Omega_T$ for all $j < k$ (if $k=1$ no equality is needed).
    Write $z := u_1 - u_2$ and $S := \mathbf{a}_2(x, t, u_2) - \mathbf{a}_1(x, t, u_1)$. 
    Then we may expand
    \begin{equation}\label{eq: expansion of S at step k}
        S = \sum_{j < k} \big(a_{r_j,1}(x,t,u_2)-a_{r_j,1}(x,t,u_1)\big)
        + \eps^{r_k + 1} H_k(x,t,v) + e_k,
    \end{equation}
    where we used homogeneity and added the term $\eps^{r_k + 1}H_k(x,t,v)=H_k(x,t,\eps v)$, which is then subtracted in the remainder term
    \begin{align*}
        e_k &:= \big(a_{r_k, 2}(x,t,u_2) - a_{r_k,2}(x,t,\eps v) \big) - \big(a_{r_k, 1}(x,t,u_1) - a_{r_k,1}(x,t,\eps v) \big)\\
        &+ \sum_{j > k} \big( a_{r_j, 2} (x,t,u_2) - a_{r_j, 1}(x,t,u_1) \big) + R_{N, 2}(x, t, u_2) - R_{N, 1}(x, t, u_1).
    \end{align*}
    By \eqref{eq: E1}--\eqref{eq: E2}, and by \eqref{eq: a L2-norm estimate} for the terms with $j > k$, we have
    \begin{align}\label{eq: estimate for e_k}
    \begin{split}
        \norm{e_k}{L^2(\Omega_T)} &\leq C \big( \eps^{r_k} \eps^{r_1 + 1} + \eps^{r_{k+1} + 1} + \eps^{r_{N + 1} + 1}\big)\\ 
        &= C\eps^{r_k + 1} \big( \eps^{r_1} + \eps^{r_{k+1} - r_k} + \eps^{r_{N + 1} - r_k} \big)=o(\eps^{r_k+1}).
    \end{split}
    \end{align}

    Then \eqref{eq: expansion of S at step k} holds in $\Omega_T$, and \eqref{eq: energy-estimate for u in linear wave-eq},
    \eqref{eq: E1}, \eqref{eq: estimate for e_k}, \eqref{eq: E2}, and \eqref{eq: a L2-norm estimate} give
    \begin{equation*}
        \norm{z}{E^1(\Omega_T)} \leq C_T \norm{S}{L^2(\Omega_T)} \leq C \eps^{r_1} \norm{z}{E^1(\Omega_T)} + C \eps^{r_k + 1} \norm{H_k(\cdot,\cdot,v)}{L^2(\Omega_T)} + o(\eps^{r_k + 1}),
    \end{equation*}
    so that 
    \begin{equation}\label{eq: est for u1-u2}
        \norm{z}{E^1(\Omega_T)} \leq C \eps^{r_k + 1}
    \end{equation}
    for small $\eps$. 
    Consequently, by \eqref{eq: E1} and \eqref{eq: est for u1-u2} we can estimate \eqref{eq: expansion of S at step k} by
    \begin{align*}
        \Vert S-\eps^{r_k + 1}H_k(\cdot,\cdot,v)\Vert_{L^2(\Omega_T)} 
        &\leq
        C\eps^{r_1}\Vert z\Vert_{E^1(\Omega_T)}
        + C\Vert e_k\Vert_{L^2(\Omega_T)}\\
        &\leq C\eps^{r_1+r_k+1 }
        +C \Vert e_k\Vert_{L^2(\Omega_T)}=o(\eps^{r_k+1})
    \end{align*}
    by \eqref{eq: estimate for e_k}.
    Finally, by Proposition~\ref{prop: general int identity} and the Cauchy-Schwarz inequality we have
    \begin{equation*}
        0 = \int_{\Omega_T} S v_0 \diff x \diff t = \eps^{r_k + 1} \left( \int_{\Omega_T} H_k(x,t,v) v_0 \diff x \diff t + o(1) \right) \qquad \text{ as } \eps \to 0.
    \end{equation*}
    Dividing by $\eps^{r_k + 1}$ and letting $\eps \to 0$ gives $\int_{\Omega_T}H_k(x,t,v)v_0 \diff x\diff t=0$ for all solutions $v$ of \eqref{eq: linear wave-eq v} with $f_1\big|_{t=0}=0$. This is exactly the situation of Lemma~\ref{lemma: int identity with v for pos homog}, which as in proof of Theorem~\ref{thm: uniqueness for one q} gives
    \eqref{eq: int G vrvv0 = 0} for $\mathbf{G} = \mathbf{G}_k^\pm$ and $r = r_k$. 
    Thus we have reduced the problem to the recovery of one term, which is done in the proof of Theorem~\ref{thm: uniqueness for one q}, using the Radon transform, and the support theorem in Proposition~\ref{prop: support theorem L1}. It follows that
    \begin{equation*}
        a_{r_k, 1} = a_{r_k, 2} \text{ a.e. in } D.
    \end{equation*}
    This concludes the induction and the claim follows.
\end{proof}

Finally, polynomial nonlinearities
\begin{equation*}
    \mathbf{a}(x,t,u)=\sum_{m=2}^Mq_m(x,t)u^m, \qquad M \geq 2
\end{equation*}
can be determined provided the potentials $q_m$ are smooth enough for the forward problem (see e.g.,~\cite[Lemma~1]{lassas_uniqueness_2022}). Indeed, for integer $r\geq1$, we may take $q^+=q_m$ and $q^-=(-1)^{m-1}q_m$ (so $r=m-1$). The monomials satisfy the same pointwise difference bound, and the small-data $L^\infty$ estimate supplies the factors of $\varepsilon^r$ in the induction. The conditions on $r>0$ given in Assumption~\ref{assu: cond for a}(ii) are not needed, as long as the forward problem is well-posed.
Since the linearized waves satisfy $v\geq0$, we have $v^{r+1}=|v|^rv$, and the same Radon transform argument as above recovers each coefficient.

\subsection{Recovering the exponents}\label{sec: polyhomogeneous exponents}

Lastly, we show that the DN-map uniquely determines also the exponents of the nonlinear term, i.e. we prove Theorem~\ref{thm: polyhomogeneous exponents}.

\begin{proof}[Proof of Theorem~\ref{thm: polyhomogeneous exponents}]
    This is a straightforward consequence of Theorem~\ref{thm: polyhomogeneous potentials}.

    Let us define $\mathcal{E} := \mathcal{E}_1 \cup \mathcal{E}_2$ and set $q_{r, \ell}^\pm \equiv 0$ if $r \in \mathcal{E} \setminus \mathcal{E}_\ell$. Now we can reformulate both $a_1$ and $a_2$ as a sum over $\mathcal{E}$ as
    \begin{equation}\label{eq: a_ell reformulated}
        \mathbf{a}_\ell (x, t, s) = \sum_{r \in \mathcal{E}} a_{r,\ell}(x,t,s), \quad \ell = 1, 2.
    \end{equation}

    Now by Theorem~\ref{thm: polyhomogeneous potentials}, if $\Lambda_1 = \Lambda_2$, we have $q_{r, 1}^\pm = q_{r, 2}^\pm$ a.e. in $D$ for all $r \in \mathcal{E}$. Consequently, by \eqref{eq: a_ell reformulated} we have $\mathbf{a}_1 = \mathbf{a}_2$ a.e. in $D\times\R$.

    Let us additionally assume that for all $r \in \mathcal{E}_\ell$, we have $a_{r, \ell} \not \equiv 0$ in $D\times \R$. Suppose, for the sake of contradiction, that $\mathcal{E} \setminus \mathcal{E}_2 \neq \emptyset$. Then, for any $r \in \mathcal{E} \setminus \mathcal{E}_2 \subset \mathcal{E}_1$, we have $a_{r, 2} \equiv 0$ in $D\times\R$. By Theorem~\ref{thm: polyhomogeneous potentials}, it follows that $a_{r, 1} = a_{r, 2} \equiv 0$ in $D\times\R$, which contradicts our additional assumption. The argument is symmetric and therefore we have $\mathcal{E} \setminus \mathcal{E}_\ell = \emptyset$ for $\ell = 1, 2$, i.e. $\mathcal{E}_1 = \mathcal{E}_2$. 
\end{proof}

\section*{Acknowledgements}

This work was supported by the Research Council of Finland (Flagship of Advanced Mathematics for Sensing Imaging and Modelling grant 359186) and the Emil Aaltonen Foundation.

\section*{AI Disclosure}

The results and arguments are the authors' own. Generative AI (Claude Fable 5.2 and Claude Opus 5.5, Anthropic) was used to check proofs, suggest corrections and edits to the text, and assist with the literature search.  The authors have verified all arguments and references and take full responsibility for the content of the manuscript.

\appendix

\section{Auxiliary results}\label{app: auxiliary results}

\begin{lemma}\label{lemma: Green}
    Let $F \in L^2(\Omega_T)$, $f\in H^1(\Sigma)$ with $f\big|_{t=0}=0$, and let $z \in E^1(\Omega_T)$ be the solution of \eqref{eq: linear initial-boundary wave-eq} with the source $F$, boundary values $f$ and $\psi_0 = \psi_1 = 0$. Then
    \begin{equation}\label{eq: Green identity general}
        \int_{\Omega_T} \big( F \Phi - z \, \Box\Phi \big) \diff x \diff t = 
        -\int_\Sigma \partial_\nu z \, \Phi \diff \Sigma
        + \int_\Sigma f\,\partial_\nu\Phi\,\diff\Sigma
    \end{equation}
    for every $\Phi \in C^2(\overline{\Omega} \times [0, T])$ with $\Phi|_{t = T} = \partial_t \Phi|_{t = T} = 0$.
\end{lemma}
\begin{proof}
    Choose $F_k \in C^\infty_c(\Omega \times (0, T))$ and $f_k \in C^\infty(\partial\Omega\times[0,T])$ with $F_k \to F$ in $L^2(\Omega_T)$ and $f_k=0$ near $t=0$ with $f_k\to f$ in $H^1(\Sigma)$. Let $z_k$ be the solution of \eqref{eq: linear initial-boundary wave-eq} with the source $F_k$, boundary values $f_k$, and zero initial values. 
    Then extending $f_k$ to $\tilde f_k\in C^\infty(\overline{\Omega} \times [0, T])$ with $\tilde f_k=0$ near $t=0$ gives that $y_k=z_k-\tilde f_k$ solves a wave equation with source $F_k-\square\tilde f_k$ and zero initial and boundary values.
    Then by \cite[Section~7.2.3, Theorem~7]{evans2010pde}, $y_k\in C^\infty(\overline{\Omega} \times [0, T])$, so also $z_k \in C^\infty(\overline{\Omega} \times [0, T])$.  By Green's second identity in $x$ and $z_k|_\Sigma = f_k$,
    \begin{align*}
        \int_{\Omega_T} F_k \Phi \diff x \diff t 
        &= \int_{\Omega_T} (\partial_t^2 z_k - \Delta z_k) \Phi \diff x \diff t \\
        &= \int_{\Omega_T} z_k \, \Box\Phi \diff x \diff t - \int_\Sigma \partial_\nu z_k \, \Phi \diff \Sigma
         + \int_\Sigma f_k\,\partial_\nu\Phi\,\diff\Sigma  
    \end{align*}
    where the boundary terms at $t=0$ and $t=T$ vanish, because by assumption $z_k=\partial_t z_k=0$ initially and $\Phi(T)=\partial_t \Phi(T)=0$. 
    Since $\norm{F_k - F}{L^1([0, T]; L^2(\Omega))} \leq T^{1/2} \norm{F_k - F}{L^2(\Omega_T)}$ and $f_k\to f$ in $H^1(\Sigma)$,  Theorem~\ref{thm: linear eq has a solu} gives $z_k \to z$ in $C([0, T]; L^2(\Omega))$, and $\partial_\nu z_k \to \partial_\nu z$ in $L^2(\Sigma)$. As $\Phi$, $\Box\Phi$, $\Phi|_\Sigma$, and $\partial_\nu \Phi$ are bounded, letting $k \to \infty$ proves \eqref{eq: Green identity general}.
\end{proof}

The domain of dependence for solutions in the energy class is standard, but we could not locate a statement covering sources and boundary values supported in a general future set. Some relevant results are \cite[Theorem~2.47]{kachalov_inverse_2001}, where a proof is sketched. We  give a proof following the energy argument of \cite[Section~2.4.3, Theorem~6]{evans2010pde} for smooth solutions, and extend the result to $E^1$ by duality.
\begin{lemma}\label{lemma: domain of dependence}
    Let $A \subset \overline{\Omega}_T$ be a closed future set, let $F \in L^2(\Omega_T)$ vanish outside $A$, let $f \in H^1(\Sigma)$ with $f|_{t = 0} = 0$ vanish outside $A \cap \Sigma$, and let $u \in E^1(\Omega_T)$ be the solution of \eqref{eq: linear initial-boundary wave-eq} with the data $F$, $f$ and $\psi_0 = \psi_1 = 0$. Then $u = 0$ a.e. outside $A$ and $\partial_\nu u = 0$ a.e. on $\Sigma\setminus A$.
\end{lemma}
\begin{proof}
    Let $\Phi \in C^\infty(\overline{\Omega} \times [0,T])$ satisfy
    \begin{equation*}
        \begin{cases}
            \square \Phi=g,&\text{in }\Omega_T,\\
            \Phi=\varphi,&\text{on }\Sigma,\\
            \Phi(x,0)=\partial_t\Phi(x,0)=0,&\text{in }\Omega.
        \end{cases}
    \end{equation*}
    Let $(x_0,t_0)\in\overline{\Omega}\times(0,T]$ be such that
    $g=0$ on the backward cone
    \[
        K(x_0,t_0):=\{(x,t)\in\overline{\Omega}\times[0,t_0]:
        |x-x_0|\le t_0-t\}
    \]
    and $\varphi =0$ on $K(x_0,t_0)\cap\Sigma$.
    We claim that $\Phi(x_0,t_0)=0$.
    
    For $0\le t<t_0$, define
    \[
        D(t):=\Omega\cap \mathbb{B}_{t_0-t}(x_0)\qquad
        \text{and}
        \qquad
        E(t):=\frac12\int_{D(t)}\bigl(|\partial_t\Phi|^2+|\nabla\Phi|^2\bigr)
    \,dx.
    \]
    Let us denote $e=\tfrac12(|\partial_t\Phi|^2+|\nabla\Phi|^2)$.
    For $0\le s<t<t_0$ we have $D(t)\subset D(s)$ and, with $\omega_n=|\mathbb{B}_1(0)|$,
    \[
        |D(s)\setminus D(t)|\le \omega_n\big((t_0-s)^n-(t_0-t)^n\big)\le n\,\omega_n t_0^{\,n-1}(t-s).
    \]
    Writing
    \[
        E(s)-E(t)=\int_{D(t)}\big(e(\cdot,s)-e(\cdot,t)\big)\,dx+\int_{D(s)\setminus D(t)}e(\cdot,s)\,dx
    \]
    and using that $e$ and $\partial_t e$ are bounded on $\overline\Omega\times[0,T]$, we get
    $|E(s)-E(t)|\le C|t-s|$, so $E$ is Lipschitz.
    By Sard's theorem \cite[Thm 6.10]{lee_introduction_2012} 
    applied to
    $y\mapsto|y-x_0|^2$ on $\partial\Omega$, for a.e.\ $t\in(0,t_0)$ the sphere $\partial \mathbb{B}_{t_0-t}(x_0)$ meets
    $\partial\Omega$ transversally wherever they intersect. At such a time the intersection has zero surface measure
    on the sphere, so by dominated convergence $\rho\mapsto\int_{\partial \mathbb{B}_\rho(x_0)}\mathbf 1_\Omega e\,dS$ is
    continuous at $\rho=t_0-t$, and differentiating $E$ in polar coordinates gives
    \[
        E'(t)=\int_{D(t)}\partial_t e\,dx-\int_{\Omega\cap\partial \mathbb{B}_{t_0-t}(x_0)}e\,dS .
    \]
    Moreover $D(t)$ is then a Lipschitz domain. Using $\partial_t^2\Phi=\Delta\Phi+g$ and the divergence theorem \cite[Thm 3.34]{mclean2000strongly} on $D(t)$, we obtain
    \begin{multline*}
        E'(t)
        =\int_{D(t)}\partial_t\Phi\,g\,dx
        +\int_{\partial\Omega\cap \mathbb{B}_{t_0-t}(x_0)}
        \partial_t\Phi\,\partial_\nu\Phi\,dS\\
        \quad
        +\int_{\Omega\cap\partial \mathbb{B}_{t_0-t}(x_0)}
        \bigl(
        \partial_t\Phi\,\partial_r\Phi
        -\frac12\bigl(|\partial_t\Phi|^2+|\nabla\Phi|^2\bigr)
        \bigr)\,dS,
    \end{multline*}
    where
    \[
        \partial_r\Phi
        :=\nabla\Phi\cdot\frac{x-x_0}{|x-x_0|}.
    \]
    The first integral vanishes since $g=0$ on $K(x_0,t_0)$. For the second term, note that for $(y,t) \in K(x_0,t_0)\cap\Sigma$ the segment $\{(y,s) : 0 \le s \le t\}$ lies in $K(x_0,t_0)$, so $\varphi(y,\cdot) = 0$ on $[0,t]$ so the time-derivative $\partial_t\Phi=\partial_t\varphi =0$ on $K(x_0,t_0)\cap \Sigma$. Moreover,
    because
    \[
        \partial_t\Phi\,\partial_r\Phi
        \leq
        |\partial_t\Phi\,\partial_r\Phi|
        \leq
        \frac12\bigl(|\partial_t\Phi|^2+|\nabla\Phi|^2\bigr)
    \]
    then on $\partial \mathbb{B}_{t_0-t}(x_0)$,
    \[
        \partial_t\Phi\,\partial_r\Phi
        -
        \frac12\bigl(|\partial_t\Phi|^2+|\nabla\Phi|^2\bigr)
        \leq 0.
    \]
    Hence $E'(t)\le0$ for a.e.
    $t\in(0,t_0)$. Since $E(0)=0$, $E(t)\ge0$, and $E$ is Lipschitz, we obtain
    $E(t)=0$ for all $t<t_0$.
    
    Consequently, $\partial_t\Phi=0$ in the interior of $K(x_0,t_0)$.
    If $x_0\in\Omega$, then
    $\Phi(x_0,t)=\Phi(x_0,0)=0$ for $0\le t<t_0$,
    and continuity gives $\Phi(x_0,t_0)=0$.
    If $x_0\in\partial\Omega$, then $\Phi(x_0,t_0) = \varphi(x_0,t_0) = 0$ since $(x_0,t_0) \in K(x_0,t_0)\cap\Sigma$.
    
    Let $g\in C^\infty_c\bigl((\Omega\times(0,T))\setminus A\bigr)$, $\varphi\in C_c^\infty(\Sigma\setminus A)$, and let now $\Phi$ be the solution of 
    \[
        \begin{cases}
            \square \Phi=g,&\text{in }\Omega_T,\\
            \Phi=\varphi,&\text{on }\Sigma,\\
            \Phi(\cdot,T)=\partial_t\Phi(\cdot,T)=0,&\text{in }\Omega.
        \end{cases}
    \]
    As in the proof of Lemma~\ref{lemma: Green}, $\Phi\in C^\infty(\overline{\Omega}\times[0,T])$.
    Let $(x_0,t_0)\in A$ with $t_0<T$. Since
    \[
        J^+((x_0,t_0))\cap\overline{\Omega}_T\subset A,
    \]
    then $g$ vanishes in $J^+((x_0,t_0))$ and $\varphi$ in $J^+((x_0,t_0))\cap\Sigma$. The function 
    $h(x,t)=\Phi(x,T-t)$ is smooth and satisfies
    \[
        \begin{cases}
            \square h=g(x,T-t),&\text{in }\Omega_T,\\
            h(x,t)=\varphi(x,T-t),&\text{on }\Sigma,\\
            h(x,0)=\partial_t h(x,0)=0,&\text{in }\Omega
        \end{cases}
    \]
    where $g(x,T-t)$ vanishes on $K(x_0,T-t_0)$ and $\varphi(x,T-t)$ on $K(x_0,T-t_0)\cap\Sigma$, because the time-reversal $t\mapsto T-t$ maps $K(x_0,T-t_0)$ onto $J^+((x_0,t_0))\cap\overline\Omega_T \subset A$. 
    By the first step, $\Phi(x_0,t_0)=0$. For $t_0=T$, this follows from
    the final condition. Hence $\Phi=0$ on $A$. Moreover, $\partial_\nu\Phi = 0$ a.e. on $A \cap \Sigma$: if $(y, t) \in A \cap \Sigma$ and $t < t' \leq T$, then $\big( \overline{\Omega} \cap \overline{B}(y, t' - t) \big) \times \{t'\} \subset J^+((y, t)) \cap \overline{\Omega}_T \subset A$, so $\Phi(\cdot, t')$ vanishes on a relative neighborhood of $y$ and $\partial_\nu\Phi(y, t') = 0$. By continuity, then $\partial_\nu\Phi(y, t) = 0$.

    Now Lemma~\ref{lemma: Green} gives
    \begin{equation*}
        \int_{\Omega_T} u \, g \diff x \diff t = 
        \int_{\Omega_T} F \, \Phi \diff x \diff t 
        + \int_\Sigma \partial_\nu u\,\Phi\,\diff\Sigma
        - \int_\Sigma f \, \partial_\nu\Phi \diff \Sigma 
        = \int_\Sigma \partial_\nu u\,\varphi\,\diff\Sigma,
    \end{equation*}
    because $F = 0$ a.e. outside $A$ and $\Phi = 0$ on $A$, while $f = 0$ a.e. outside $A \cap \Sigma$ and $\partial_\nu\Phi = 0$ a.e. on $A \cap \Sigma$. Thus
    \begin{equation*}
        \int_{\Omega_T} u \, g \diff x \diff t = 
        \int_\Sigma \partial_\nu u\,\varphi\,\diff\Sigma,
    \end{equation*}
    where taking $g=0$ implies $\partial_\nu u=0$ in $\Sigma\setminus A$ and taking $\varphi=0$ implies $u=0$ outside $A$.
\end{proof}

Finally, we give a proof of Helgason's support theorem for compactly supported $L^1$ functions on general compact convex sets.
\begin{proof}[Proof of Proposition~\ref{prop: support theorem L1}]
    Regard $F$ as a compactly supported distribution.
    By \cite[Chapter~I, Proposition~5.8]
    {helgason1999radonBook}, its distributional Radon
    transform, defined by duality as in \cite{boman_quinto_1987},
    agrees with $\radonR (F)$.

    Fix $\theta_0\in\S^{n-1}$ and $\varepsilon>0$.
    By continuity of $M_C$, there is a neighbourhood
    $V$ of $\theta_0$ such that
    \[
        M_C(\theta)<M_C(\theta_0)+\varepsilon,
        \qquad \theta\in V.
    \]
    Then $M_C(\theta) - \eta < d$ for $\theta \in V$ and
    $\eta > M_C(\theta_0) - d + \varepsilon$, so the assumption,
    together with Lemma~\ref{lemma: RG with a fixed theta in Lp} (applied to $\mathbbm{1}_{[0,1]}\otimes F$ since $F$ is time-independent) and Tonelli's
    theorem, implies that $\radonR (F)$ vanishes
    a.e. on
    \[
        V\times(M_C(\theta_0)-d+\varepsilon,\infty),
    \]
    and hence also in the distributional sense.
    By the half-space support theorem
    \cite[Theorem~2.1]{boman_quinto_1987},
    \[
        F=0\quad\text{a.e. on }
        \{x:x\cdot\theta_0>M_C(\theta_0)-d+\varepsilon\}.
    \]
    Letting $\varepsilon\to0$ and varying $\theta_0\in \S^{n-1}$
    gives
    \[
        \supp(F)\subset
        \bigcap_{\theta\in\S^{n-1}}
        \{x:x\cdot\theta\le M_C(\theta)-d\}
        =K_d(C),
    \]
    where $\supp(F)$ is the support of the distribution $F$,
    and the last equality follows from
    \[
        \max_{y \in \overline{\mathbb{B}_d(x)}} y \cdot \theta = x \cdot \theta + d
    \]
    and the fact that $C=\bigcap_{\theta\in\S^{n-1}}
    \{x:x\cdot\theta\le M_C(\theta)\}$. 
\end{proof}

\bibliography{refs} 
\bibliographystyle{abbrv}

\noindent{\footnotesize E-mail addresses:\\
Suvi Anttila: suvi.m.anttila@oulu.fi\\
Teemu Tyni: teemu.tyni@oulu.fi
}

\end{document}